\documentclass[12pt]{article}
\usepackage{color}
\usepackage{graphicx}
\usepackage{subcaption} % ¼ÓÔØ subcaption ºê°ü£¬ÓÃÓÚ×ÓͼÅÅ°æ
\usepackage{amssymb,amsmath,graphicx,acronym,amsfonts}
\usepackage[square, comma, sort&compress, numbers]{natbib}
\usepackage{enumerate}
\usepackage{epstopdf}

\newtheorem{corollary}{Corollary}[section]
\newtheorem{theorem}{Theorem}[section]
\newtheorem{lemma}{Lemma}[section]
\newtheorem{definition}{Definition}[section]
\newtheorem{proposition}{Proposition}[section]
\newtheorem{example}{Example}[section]
\newtheorem{assum}{Assumption}[section]

\newtheorem{Remark}{Remark}[section]

\numberwithin{equation}{section}
\def\x{{\bf x}}
\def\y{{\bf y}}
\def\z{{\bf z}}

\def\u{{\bf u}}
\def\v{{\bf v}}
\def\A{{\cal A}}

\def\bc{\begin{corl}}
\def\bc{\end{corl}}
\usepackage{algorithm}
\usepackage{algpseudocode}
\algrenewcommand\algorithmicrequire{\textbf{Input:}}
\algrenewcommand\algorithmicensure{\textbf{Output:}}
\def\br{\begin{Remark}}
\def\er{\end{Remark}}
\def\bs{\begin{assum}}
\def\es{\end{assum}}
\def\bt{\begin{theorem}}
\def\et{\end{theorem}\vskip 3pt}
\def\bl{\begin{lemma}}
\def\el{\end{lemma}}
\def\ep{\end{proposition}}
\def\bp{\begin{proposition}}
\def\qed{\hfill{$\Box$}\vskip 5pt}
\def\be{\begin{example}}
\def\ee{\end{example}}
\def\bd{\begin{definition}}
\def\ed{\end{definition}}
\def\bc{\begin{corollary}}
\def\ec{\end{corollary}}
\def\proof{\noindent\it Proof. \hspace{1mm}\rm}
\input epsf
\begin{document}
\title{\bf A Coercive Reformulation and Trust-Region Newton Method for the Largest C-Eigenvalue of Piezoelectric-Type Tensors \thanks{This  work was supported by
		the National Natural Science Foundation of P.R. China (Grant No.12171064).}}
\author{Zhuolin Du, Yisheng Song\\
	School of Mathematical Sciences,  Chongqing Normal University, \\
	Chongqing, 401331, P.R. China. \\ Email: duzhuolin728@163.com (Du); yisheng.song@cqnu.edu.cn (Song)}
\date{}
\maketitle
\vspace{-0.6cm}
\begin{abstract}
The largest C-eigenvalue of a piezoelectric tensor determines the highest piezoelectric coupling constant in the piezoelectric and converse piezoelectric effects. In this paper, we focus on computing the largest C-eigenvalue of piezoelectric-type tensors. Specifically, we reformulate the constrained C-eigenvalue problem as an equivalent unconstrained optimization problem with a smooth, coercive quartic objective. Theoretically, its nonzero stationary points correspond to positive C-eigentriples, its global minimum yields the largest C-eigenvalue, and its second-order optimality conditions agree with those of the original problem. By exploiting the exact second-order information of this reformulation, we propose a trust-region Newton algorithm to solve the resulting nonconvex problem. Furthermore, global convergence to nonzero second-order stationary points is established under a mild initialization condition, and local Q-quadratic convergence is proved under a standard nondegeneracy condition. Finally, numerical experiments are reported to demonstrate the accuracy and efficiency of the proposed algorithm on practical and randomly generated tensors.
%M-eigenvalues of fourth-order partially symmetric tensors play a significant role in nonlinear elastic material analysis and quantum entanglement problems. This paper focuses on computing extreme M-eigenvalues for such tensors. To achieve this, we first reformulate the M-eigenvalue problem as a sequence of unconstrained optimization problems by introducing a shift parameter. Subsequently, we develop a memory gradient method specifically designed to approximate these extreme M-eigenvalues. Under this framework, we establish the global convergence of the proposed method. Finally, comprehensive numerical experiments demonstrate the efficacy and stability of our approach.

\smallskip



\end{abstract}

\newpage
\section{Introduction}
Tensor eigenvalue problems extend classical matrix spectral theory and arise in a variety of applications in applied mathematics and engineering \cite{qi2005,lim2005}. An important class is formed by piezoelectric-type tensors, which are third-order real tensors $\mathcal A=(a_{ijk})\in\mathbb R^{n\times n\times n}$ satisfying $a_{ijk}=a_{ikj}$ for all $i,j,k$. These tensors arise naturally in the modeling of piezoelectric and converse piezoelectric effects in continuum mechanics \cite{cj23,nj85}. To characterize the spectral properties of such tensors, Chen et al. \cite{cj23} introduced C-eigenvalues and their associated left and right C-eigenvectors. Specifically, a C-eigentriple \((\lambda,\mathbf x,\mathbf y)\) satisfies
\begin{equation}\label{1.1}
\mathcal A\mathbf y\mathbf y=\lambda\mathbf x,\qquad
\mathbf x\mathcal A\mathbf y=\lambda\mathbf y,\qquad
\|\mathbf x\|=\|\mathbf y\|=1.
\end{equation}

The largest C-eigenvalue has the variational characterization
\begin{equation}\label{1.2}
\lambda_C^{*}
=\max_{\|\mathbf x\|=\|\mathbf y\|=1}
\mathcal A\mathbf x\mathbf y\mathbf y.
\end{equation}

For a piezoelectric tensor, $\lambda_C^{*}$ determines the highest piezoelectric coupling constant and the corresponding C-eigentriple yields a best rank-one piezoelectric-type approximation \cite{cj23}. However, the resulting optimization problem is nonconvex, and computing its global maximum is NP-hard in general \cite{yl22}.

The spectral properties and numerical computation of C-eigenvalues have received considerable attention. Various eigenvalue inclusion intervals and localization sets have been developed in \cite{ll19,cc19,wc20,ly20,hl21,xs24,zw25}, while perturbation bounds for the largest C-eigenvalue were established in \cite{ll23}. For the computation of C-eigentriples, Zhao and Luo \cite{zl21} investigated the computation of all C-eigenpairs, while Liu and Mo \cite{lm22} related the C-eigenvalue problem to a fourth-order symmetric tensor Z-eigenvalue problem. Direct computational methods for three-dimensional piezoelectric-type tensors were subsequently studied in \cite{bs22,wh25}. Several algorithms have been proposed specifically for computing the largest C-eigenvalue. These include shifted eigenvalue decomposition method \cite{ly21}, convex relaxation methods \cite{yl22}, proximal alternating minimization method (PAM) \cite{wc23}, the shifted power method (SPM) \cite{zl23}, and a projection method based on a discrete normalized dynamical system \cite{cy24}. These methods provide different ways to exploit the polynomial and partially symmetric structure of \eqref{1.2}.

Unconstrained variational principles provide another approach to spectral computation. Auchmuty \cite{ag91} developed such principles for symmetric matrix eigenvalues, and Han \cite{h12} extended this approach to even-order weakly symmetric tensors. Meanwhile,  second-order methods have been developed for tensor eigenvalue computations. Jaffe et al. \cite{jw17} studied Newton correction methods for real eigenpairs of symmetric tensors, while Xu et al. \cite{xl23} analyzed feasible Newton methods for Z-eigenvalue problems. Trust-region methods on Riemannian manifolds were investigated by Absil et al. \cite{ab07}. For tensor eigenvalue problems, Hao et al. \cite{hc15} developed a feasible trust-region method for extreme Z-eigenvalues and established local quadratic convergence, while Chen and Chang \cite{cc17} proposed a trust-region algorithm using the Cayley transform to preserve spherical constraints. Chen et al. \cite{chen2021} further developed an adaptive trust-region method for generalized eigenvalues of symmetric tensors, and Li et al. \cite{Li2025} investigated global optimization strategies for feasible trust-region methods. These studies provide variational and second-order approaches to spectral computation. Here we construct and analyze a direct smooth formulation adapted to the two-block cubic structure of the C-eigenvalue problem.
%These studies highlight the potential of second-order methods for tensor eigenvalue computation. For the largest C-eigenvalue problem \eqref{1.2}, an unconstrained formulation with a smooth, coercive objective would permit direct use of Euclidean gradients and Hessians and ensure compact sublevel sets for the convergence analysis.
%These tensor trust-region approaches mainly employ sphere-constrained formulations. In contrast, the C-eigenvalue problem involves two coupled unit-sphere constraints, motivating the investigation of an equivalent unconstrained formulation suitable for second-order optimization.

In this paper, we propose a coercive unconstrained reformulation of the largest C-eigenvalue problem for piezoelectric-type tensors. We establish an exact correspondence between its nonzero stationary points and positive C-eigentriples, show that its global minimizers characterize the largest C-eigenvalue, and its second-order optimality conditions are equivalent to the original constrained problem \eqref{1.2}. Based on this formulation, we develop a trust-region Newton method and derive bounds for the C-eigentriple residual in terms of the gradient norm. We establish convergence of the gradient norm to zero and second-order stationarity of accumulation points, as well as local Q-quadratic convergence when the Hessian is positive definite at an accumulation point.

The remainder of the paper is organized as follows. Section~2 develops the coercive unconstrained reformulation and establishes its first- and second-order equivalence with the C-eigenvalue problem. Section~3 presents the trust-region Newton method and its convergence analysis. Numerical results are reported in Section~4, and Section~5 concludes the paper.

\setcounter{equation}{0}
\section{A coercive unconstrained formulation}
Throughout the paper, $\A\ne0$ is a real piezoelectric-type tensor. Vector norms are Euclidean, and matrix norms are the induced spectral norms. For $\mathbf u,\mathbf v\in\mathbb R^n$, define
$$
\mathcal A\mathbf u\mathbf v\mathbf v=\sum_{i,j,k=1}^n
a_{ijk}u_i v_jv_k,\quad
(\mathcal A\mathbf v\mathbf v)_i
=\sum_{j,k=1}^n a_{ijk}v_jv_k,
\quad(\mathbf u\mathcal A\mathbf v)_j
=\sum_{i,k=1}^n a_{ijk}u_iv_k.
$$
By the symmetry of $\mathcal A$ in its last two indices,
\begin{equation}\label{2.1}
\nabla_{\mathbf u}
(\mathcal A\mathbf u\mathbf v\mathbf v)
=
\mathcal A\mathbf v\mathbf v,
\qquad
\nabla_{\mathbf v}
(\mathcal A\mathbf u\mathbf v\mathbf v)
=
2\mathbf u\mathcal A\mathbf v.
\end{equation}

Based on \eqref{1.2}, consider the following optimization problem
%variational characterization of the largest \(C\)-eigenvalue, consider
\begin{equation}\label{2.2}
\min_{\u,\v\in\mathbb R^n}\Phi(\u,\v) = \frac14 \left(\|\u\|^2+\|\v\|^2\right)^2 -\frac{\sqrt3}{2}\mathcal A\u\v\v.
\end{equation}
The gradient of $\Phi$ is given by
\begin{equation}\label{2.3}
\begin{aligned}
\nabla_\u \Phi(\u,\v)=(\|\u\|^2+\|\v\|^2)\u-\frac{\sqrt3}{2}\mathcal{A}\v\v,\\
\nabla_\v \Phi(\u,\v)=(\|\u\|^2+\|\v\|^2)\v-\sqrt3\u\mathcal{A}\v.
\end{aligned}
\end{equation}

%$$
%\nabla^2\Phi(\mathbf u,\mathbf v)
%=
%\begin{pmatrix}
%\big(\|\mathbf u\|^2+\|\mathbf v\|^2\big) I + 2\mathbf u\mathbf u^\top
%& 2\mathbf u\mathbf v^\top - \dfrac{\sqrt{3}}{2}\mathcal A\mathbf v \\[4pt]
%2\mathbf v\mathbf u^\top - \dfrac{\sqrt{3}}{2}(\mathcal A\mathbf v)^\top
%& \big(\|\mathbf u\|^2+\|\mathbf v\|^2\big) I + 2\mathbf v\mathbf v^\top - \sqrt{3}\big(\mathbf u\mathcal A + \mathcal A\mathbf u\big)
%\end{pmatrix}
%$$
The following theorem establishes the equivalence between the unconstrained problem \eqref{2.2} and the original \(C\)-eigenvalue problem \eqref{1.1}.

%To analyze the properties of $\Phi(\u,\v)$ in (\ref{2.2}), we introduce the concept of a coercive function.
%
%\bd\label{def2.2} A binary continuous function $f(\x,\y):\mathbb{R}^{n}\times\mathbb{R}^{n}\rightarrow \mathbb{R}$ is called coercive if it satisfies $$\lim\limits_{\|(\x,\y)\|\to\infty}f(\x,\y)=+\infty.$$
%If $(\x,\y)$ satisfies the equation $\nabla f(\x,\y)=(\bf 0,\bf 0)$, then it is termed as a critical point of $f(\x,\y)$.
%\ed
%
%\bt\label{th2.1}\cite{PS88}
%Let $f(\x,\y):\mathbb{R}^{n\times n}\to \mathbb{R}$ be a continuous function. If $f(\x,\y)$ is coercive, then it has at least one global minimizer. In addition, if the first partial derivatives of $f(\x,\y)$ exist on $\mathbb{R}^{n\times n}$, the global minimizer is attained at the critical points of $f(\x,\y)$.
%\et
%
%By Theorem \ref{th2.1}, we have the following results.

%\begin{equation}
%\min\limits_{\substack{\u\in\mathbb{R}^n \\ \v\in\mathbb{R}^n}}f(\u,\v)=\frac{1}{4}(\|\u\|^2+\|\v\|^2)^2-\frac{\sqrt{3}}{2}\mathcal{A}\u\v\v.
%\end{equation}
%\begin{equation}
%g_1(\u,\v)=\nabla_\u f(\u,\v)=(\|\u\|^2+\|\v\|^2)^2\u-\frac{\sqrt{3}}{2}\mathcal{A}\cdot\v\v,
%\end{equation}
%\begin{equation}
%g_2(\u,\v)=\nabla_\v f(\u,\v)=(\|\u\|^2+\|\v\|^2)^2\v-\sqrt{3}\mathcal{A}\u\v\cdot,
%\end{equation}
%
%$$\lambda=\sqrt{\|\u\|^2+\|\v\|^2}$$
\bt\label{th2.1}
Let $\mathcal A=(a_{ijk})\in\mathbb R^{n\times n\times n}$ be a nonzero piezoelectric-type tensor, and let $\Phi$ be defined in \eqref{2.2}. Then the following statements hold.

(i) The function $\Phi$ is coercive and attains a global minimum on $\mathbb R^n\times\mathbb R^n$.

(ii) Every nonzero stationary point $(\u,\v)$ of $\Phi$ satisfies $\u\neq{\bf 0}, \v\neq{\bf 0}$, and $\|\v\|^2=2\|\u\|^2$. Moreover, $\lambda=\sqrt{\|\u\|^2+\|\v\|^2}>0$ is a C-eigenvalue of $\mathcal A$, with corresponding unit C-eigenvectors $\x=\frac{\u}{\|\u\|}, \y=\frac{\v}{\|\v\|}$. Conversely, for any C-eigentriple $(\lambda,\x,\y)$ with $\lambda>0$, the pair $\u=\frac{\lambda}{\sqrt3}\x, \v=\sqrt{\frac{2}{3}}\lambda\y$ is a nonzero stationary point of $\Phi$.

(iii) Let \(\lambda_C^*\) denote the largest \(C\)-eigenvalue of \(\mathcal A\). Then \(\lambda_C^*>0\) and
\[
\Phi_{\min}
=
\min_{\mathbf u,\mathbf v\in\mathbb R^n}
\Phi(\mathbf u,\mathbf v)
=
-\frac{1}{12}(\lambda_C^*)^4.
\]
Moreover, every global minimizer of \(\Phi\) is nonzero and corresponds to a \(C\)-eigenpair associated with \(\lambda_C^*\).
\et
\proof (i) Since $\mathcal A$ is fixed, there exists a constant $C>0$ such that
$$|\mathcal A\u\v\v|\le C\|\u\|\|\v\|^2 \le C(\|\u\|^2+\|\v\|^2)^{3/2}. $$
Consequently,
$$ \Phi(\u,\v) \ge \frac14(\|\u\|^2+\|\v\|^2)^2-\frac{\sqrt3 C}{2}(\|\u\|^2+\|\v\|^2)^{3/2}. $$
Therefore,
$$\Phi(\u,\v)\to+\infty \quad\text{as}\quad \|(\u,\v)\|\to\infty. $$
Thus, $\Phi$ is coercive and, by continuity, attains a global minimum on $\mathbb R^n\times\mathbb R^n$.

(ii) Let $(\u,\v)\neq(\bf 0,\bf 0)$ be a stationary point of $\Phi$, and set $s=\|\mathbf u\|^2+\|\mathbf v\|^2>0$. By \eqref{2.3}, the stationarity conditions are
\begin{equation}\label{2.4}
s\u=\frac{\sqrt{3}}{2}\mathcal{A}\v\v,\qquad s\v=\sqrt{3}\u\mathcal{A}\v.
\end{equation}
If either $\u=\bf 0$ or $\v=\bf0$, \eqref{2.4} implies $(\u,\v)=(\bf0,\bf0)$, a contradiction. Hence both $\u$ and $\v$ are nonzero.
%First observe that neither $\u$ nor $\v$ can be zero. Indeed, if $\v=0$, then \ref{1} gives
%$ \|\u\|^2\u=\bf 0$, and hence $\u=\bf 0$, contradicting $(\u,\v)\neq(\bf 0,\bf 0)$.
%Similarly, $\u=\bf 0$ implies $\v=\bf 0$. Thus, $\u\neq\bf 0, \v\neq\bf 0$.

Taking the inner products of \eqref{2.4} with \(\mathbf u\) and \(\mathbf v\), respectively, yields
\begin{equation}\label{2.5}
s\|\u\|^2 = \frac{\sqrt3}{2}\mathcal A\u\v\v,
\qquad
s\|\v\|^2 = \sqrt3\,\mathcal A\u\v\v.
\end{equation}
Consequently, $$\|\v\|^2=2\|\u\|^2,$$
and hence $$\|\u\|^2=\frac{s}{3},\quad \|\v\|^2=\frac{2}{3}s.$$
Define $\x=\frac{\u}{\|\u\|}$
%=\sqrt{\frac{3}{s}}\u$
and $\y=\frac{\v}{\|\v\|}$.
%=\sqrt{\frac{3}{2s}}\v$.
Then $\|\x\|=\|\y\|=1$, and \eqref{2.4} yields
$$
\begin{aligned}
\mathcal A\mathbf y\mathbf y
&=\frac{\mathcal A\mathbf v\mathbf v}{\|\mathbf v\|^2}
=\frac{2s}{\sqrt3\|\mathbf v\|^2}\mathbf u
=\sqrt{s}\mathbf x,~~
\mathbf x\mathcal A\mathbf y
&=\frac{\mathbf u\mathcal A\mathbf v}
{\|\mathbf u\|\|\mathbf v\|}
=\frac{s}{\sqrt3\|\mathbf u\|}\mathbf y
=\sqrt{s}\mathbf y.
\end{aligned}
$$
Therefore, $(\lambda,\mathbf x,\mathbf y)$ is a C-eigentriple of $\mathcal A$, where $\lambda=\sqrt{s}>0$.

Conversely, let $(\lambda,\x,\y)$ be a C-eigentriple of $\mathcal A$ with $\lambda>0$, and set

$$
\mathbf u=\frac{\lambda}{\sqrt3}\mathbf x,
\qquad
\mathbf v=\sqrt{\frac23}\lambda\mathbf y.
$$
Then, $s=\lambda^2$. Substituting these expressions into \eqref{2.4} and using \eqref{1.1} gives
$$
\nabla_{\mathbf u}\Phi(\mathbf u,\mathbf v)=\mathbf0,
\qquad
\nabla_{\mathbf v}\Phi(\mathbf u,\mathbf v)=\mathbf0.
$$
Thus $(\mathbf u,\mathbf v)$ is a nonzero stationary point of $\Phi$.

%Then
%$\mathcal A\y\y=\lambda \x, \x\mathcal A\y=\lambda\y$. Set $\u=p\x,~\v=q\y$, where \(p,q>0\). The gradients are
%$$
%\begin{aligned}
%\nabla_\u\Phi&=(\|\u\|^2+\|\v\|^2)\u-\frac{\sqrt3}{2}\mathcal A\v\v\\
%&=(p^2+q^2)p\x-\frac{\sqrt3}{2}q^2\mathcal A\y\y\\
%&=(p^2+q^2)p\x-\frac{\sqrt3}{2}q^2\lambda \x,
%\end{aligned}$$
%$$ \begin{aligned}
%\nabla_\v\Phi&=(\|\u\|^2+\|\v\|^2)\v-\sqrt3\u\mathcal A\v\\
%&=(p^2+q^2)q\y-\sqrt3pq\x\mathcal{A}\y\\
%&=(p^2+q^2)q\y-\sqrt3 pq\lambda\y.
%\end{aligned}$$
%Choose $p=\frac{\sqrt3}{3}\lambda, q=\frac{\sqrt{6}}{3}\lambda$,
%Then $p^2+q^2 =\frac{\lambda^2}{3}+\frac{2\lambda^2}{3}=\lambda^2$. Consequently, $\nabla_\u\Phi(\u,\v)=\bf 0,~\nabla_\v\Phi(\u,\v)=\bf 0$.
%Thus, $(\mathbf u,\mathbf v)$ and is a nonzero stationary point of $\Phi$.

(iii) Since $\mathcal A$ is nonzero and symmetric in its last two indices, there exists a unit vector \(\mathbf y_0\) such that \(\mathcal A\mathbf y_0\mathbf y_0\ne\mathbf0\). Setting
$\mathbf x_0=\frac{\mathcal A\mathbf y_0\mathbf y_0} {\|\mathcal A\mathbf y_0\mathbf y_0\|}$, by \eqref{1.2}, it holds that
\[
\lambda_C^*
\ge \mathcal A\mathbf x_0\mathbf y_0\mathbf y_0
=\|\mathcal A\mathbf y_0\mathbf y_0\|>0.
\]

At any nonzero stationary point \((\mathbf u,\mathbf v)\), by \eqref{2.3}, we have
\[
\bigl(\|\mathbf u\|^2+\|\mathbf v\|^2\bigr)^2
=\frac{3\sqrt3}{2}\mathcal A\mathbf u\mathbf v\mathbf v.
\]
By (ii), the corresponding C-eigenvalue is
\(\lambda=(\|\mathbf u\|^2+\|\mathbf v\|^2)^{1/2}>0\). Hence,
\[
\Phi(\mathbf u,\mathbf v)=-\frac1{12}\lambda^4.
\]

Since \(\lambda_C^*>0\), (ii) guarantees the existence of a nonzero stationary point with objective value \(-(\lambda_C^*)^4/12<0\). Let \((\widehat{\mathbf u},\widehat{\mathbf v})\) be an arbitrary global minimizer of \(\Phi\), whose existence follows from (i). Since
\[
\Phi_{\min}
\le-\frac1{12}(\lambda_C^*)^4<0),
\]
the global minimizer is nonzero and hence is a stationary point. By (ii), it corresponds to a positive \(C\)-eigenvalue \(\widehat\lambda\le\lambda_C^*\). Therefore,
\[
-\frac1{12}(\lambda_C^*)^4
\le
-\frac1{12}\widehat\lambda^4
=\Phi_{\min}
\le
-\frac1{12}(\lambda_C^*)^4.
\]

Thus,
\[
\Phi_{\min}=-\frac1{12}(\lambda_C^*)^4,
\]
and \(\widehat\lambda=\lambda_C^*\). This completes the proof.
\qed
\begin{Remark}
By \cite[Theorem~2.3(b)]{cj23} (which also follows directly from \eqref{1.1}), if $(\lambda,\mathbf{x},\mathbf{y})$ is a C-eigentriple of $\mathcal{A}$, then $(\lambda,\mathbf{x},-\mathbf{y})$, $(-\lambda,-\mathbf{x},\mathbf{y})$, and $(-\lambda,-\mathbf{x},-\mathbf{y})$ are also C-eigentriples. Consequently, $\lambda_{C}^{\min}=-\lambda_{C}^{*}$, and by Theorem~\ref{th2.1}(ii), every nonzero C-eigenvalue of $\mathcal{A}$ can be recovered, up to sign, from a nonzero stationary point of $\Phi$.
\end{Remark}

To analyze the second-order optimality conditions of \eqref{2.2} and its relation to \eqref{1.2}, define
$\mathbf B(\mathbf v),\mathbf M(\mathbf u)\in\mathbb R^{n\times n}$ by
\[
[\mathbf B(\mathbf v)]_{ij}=\sum_{k=1}^n a_{ijk}v_k,
\qquad
[\mathbf M(\mathbf u)]_{jk}=\sum_{i=1}^n a_{ijk}u_i.
\]
Then
$
\mathbf B(\mathbf v)\mathbf v=\mathcal A\mathbf v\mathbf v,
~
\mathbf M(\mathbf u)\mathbf v=\mathbf u\mathcal A\mathbf v
$ and ${\bf M}(\u)$ is symmetric. Setting
$s=\|\mathbf u\|^2+\|\mathbf v\|^2$, the Hessian of \(\Phi\) is given by
\begin{equation}\label{2.6}
\nabla^{2}\Phi(\u,\v)
=\begin{pmatrix}
s{\bf I}_n+2\u\u^\top &
2\u\v^\top-\sqrt3{\bf B}(\v)
\\[1mm]
2\v\u^\top-\sqrt3{\bf B}(\v)^\top &
s{\bf I}_n+2\v\v^\top-\sqrt3{\bf M}(\u)
\end{pmatrix}.
\end{equation}

On the other hand, the Lagrangian of \eqref{1.2} is
\[
\mathcal{L}(\mathbf x,\mathbf y,\mu_{1},\mu_{2})=\mathcal{A}\x\y\y-\frac{\mu_{1}}{2}(\|\x\|^{2}-1)-\frac{\mu_{2}}{2}(\|\y\|^{2}-1).
\]
At any feasible point $(\x,\y)$ satisfying the first-order optimality conditions $\nabla_{x}\mathcal{L}=0$ and $\nabla_{y}\mathcal{L}=0$, taking inner products with $\x$ and $\y$ yields $\mu_{1}=\lambda$ and $\mu_{2}=2\lambda$, where $\lambda=\mathcal{A}\x\y\y$. Hence, the first-order optimality conditions of \eqref{1.2} reduce to the C-eigenvalue equations \eqref{1.1}. In particular, at a C-eigentriple $(\lambda,\x,\y)$,
\begin{equation}\label{2.7}
\nabla^{2}_{(\x,\y)}\mathcal{L}(\x,\y,\lambda)=
\begin{pmatrix}
-\lambda {\bf I}_{n} & 2{\bf B}(\y)\\
2{\bf B}(\y)^{\top} & 2{\bf M}(\x)-2\lambda {\bf I}_{n}
\end{pmatrix}.
\end{equation}
Denote the tangent space of the constraints at $(\x,\y)$ by
\[
\mathcal{T}=\{(\boldsymbol\xi^{\top},\boldsymbol\eta^{\top})^{\top}\in\mathbb{R}^{2n}: \x^{\top}\boldsymbol\xi=0,\; \y^{\top}\boldsymbol\eta=0\}.
\]
The following proposition establishes the exact equivalence between the second-order optimality conditions of \eqref{1.2} and \eqref{2.2}.

\begin{proposition}\label{prop1}
Let $(\lambda,\x,\y)$ be a C-eigentriple of $\mathcal{A}$ with $\lambda>0$, and let $\u=\frac{\lambda}{\sqrt{3}}\x$, $\v=\sqrt{\frac{2}{3}}\lambda \y$ be the corresponding nonzero stationary point of $\Phi$. Then $\nabla^{2}\Phi(\u,\v)\succeq 0$ if and only if
\[
\mathbf d^{\top}\nabla^{2}_{(\x,\y)}\mathcal{L}(\x,\y,\lambda)\mathbf d\le 0,
\qquad \forall\, \mathbf d\in\mathcal{T}.
\]
Moreover, $\nabla^{2}\Phi(\u,\v)\succ 0$ if and only if
\[
\mathbf d^{\top}\nabla^{2}_{(\x,\y)}\mathcal{L}(\x,\y,\lambda)\mathbf d<0,
\qquad \forall\, \mathbf d\in\mathcal{T}\setminus\{\mathbf 0\}.
\]
\end{proposition}

\proof
Since $\|\x\|=\|\y\|=1$ and $\lambda>0$, every $\mathbf h\in\mathbb{R}^{2n}$ admits a unique decomposition
\[
\mathbf h=\mathbf r+\mathbf w,
\qquad
\mathbf r=\begin{pmatrix}\alpha \x\\ \beta \y\end{pmatrix},
\qquad
\mathbf w=\begin{pmatrix}\frac{\lambda}{\sqrt{3}}\boldsymbol \xi\\ \sqrt{\frac{2}{3}}\lambda\boldsymbol \eta\end{pmatrix},
\]
where $\alpha,\beta\in\mathbb{R}$ and $\mathbf d=(\boldsymbol \xi^{\top},\boldsymbol\eta^{\top})^{\top}\in\mathcal{T}$. In particular, $\mathbf h={\bf 0}$ if and only if $\alpha=\beta=0$ and $\mathbf d={\bf 0}$.

Note that $s=\|\u\|^{2}+\|\v\|^{2}=\lambda^{2}$, ${\bf B}(\v)=\sqrt{\frac{2}{3}}\lambda {\bf B}(\y)$, and ${\bf M}(\u)=\frac{\lambda}{\sqrt{3}}{\bf M}(\x)$. By \eqref{1.1}, we have ${\bf B}(\y)\y=\mathcal{A}\y\y=\lambda \x$ and ${\bf B}(\y)^{\top}\x={\bf M}(\x)\y=\x\mathcal{A}\y=\lambda \y$. Applying \eqref{2.6} to $(\x^{\top},{\bf0}^{\top})^{\top}$ and $({\bf 0}^{\top},\y^{\top})^{\top}$ gives
\[
\nabla^{2}\Phi(\u,\v)\begin{pmatrix}\x\\ {\bf0}\end{pmatrix}
=\frac{\lambda^{2}}{3}\begin{pmatrix}5\x\\ -\sqrt{2}\y\end{pmatrix},
\qquad
\nabla^{2}\Phi(\u,\v)\begin{pmatrix}{\bf0}\\ \y\end{pmatrix}
=\frac{\lambda^{2}}{3}\begin{pmatrix}-\sqrt{2}\x\\ 4\y\end{pmatrix}.
\]
Consequently, $\nabla^{2}\Phi(\u,\v)\mathbf r$ lies in $\operatorname{span}\{(\x^{\top},{\bf0}^{\top})^{\top},({\bf0}^{\top},\y^{\top})^{\top}\}$, and thus $\mathbf w^{\top}\nabla^{2}\Phi(\u,\v)\mathbf r=0$ by the orthogonality conditions in $\mathcal{T}$. Moreover,
\begin{equation}\label{2.8}
\mathbf r^{\top}\nabla^{2}\Phi(\u,\v)\mathbf r
=\frac{\lambda^{2}}{3}(5\alpha^{2}-2\sqrt{2}\alpha\beta+4\beta^{2}).
\end{equation}
On the other hand, since $\mathbf{u}^{\top}\boldsymbol{\xi}=0$ and $\mathbf{v}^{\top}\boldsymbol{\eta}=0$, it follows from \eqref{2.6} and \eqref{2.7} that
\begin{equation}\label{2.9}
\begin{aligned}
\mathbf w^{\top}\nabla^{2}\Phi(\u,\v)\mathbf w
&=\begin{pmatrix}\frac{\lambda}{\sqrt{3}}\boldsymbol\xi\\ \sqrt{\frac{2}{3}}\lambda\boldsymbol\eta\end{pmatrix}^{\!\top}
\begin{pmatrix}\lambda^{2}\mathbf I_{n} & -\sqrt{2}\lambda \mathbf B(\y)\\ -\sqrt{2}\lambda \mathbf B(\y)^{\top} & \lambda^{2}\mathbf I_{n}-\lambda \mathbf M(\x)\end{pmatrix}
\begin{pmatrix}\frac{\lambda}{\sqrt{3}}\boldsymbol\xi\\ \sqrt{\frac{2}{3}}\lambda\boldsymbol\eta\end{pmatrix}\\
&=\frac{\lambda^{3}}{3}\mathbf d^{\top}
\begin{pmatrix}\lambda \mathbf I_{n} & -2\mathbf B(\y)\\ -2\mathbf B(\y)^{\top} & 2\lambda \mathbf I_{n}-2\mathbf M(\x)\end{pmatrix}\mathbf d\\
&=-\frac{\lambda^{3}}{3}\mathbf d^{\top}\nabla^{2}_{(\x,\y)}\mathcal{L}(\x,\y,\lambda)\mathbf d.
\end{aligned}
\end{equation}
Combining \eqref{2.8} with \eqref{2.9} yields
\[
\mathbf h^{\top}\nabla^{2}\Phi(\u,\v)\mathbf h
=\frac{\lambda^{2}}{3}\big[(\alpha-\sqrt{2}\beta)^{2}+4\alpha^{2}+2\beta^{2}\big]
-\frac{\lambda^{3}}{3}\mathbf d^{\top}\nabla^{2}_{(\x,\y)}\mathcal{L}(\x,\y,\lambda)\mathbf d.
\]
Since $\lambda>0$ and the first term on the right-hand side is strictly positive whenever $(\alpha,\beta)\neq(0,0)$, the stated equivalences follow.\qed
%\begin{Remark}
%Proposition~\ref{prop1} shows that the unconstrained reformulation \eqref{2.2} preserves the second-order optimality structure of \eqref{1.2}. In particular, a nonzero second-order stationary point of $\Phi$ corresponds to a positive C-eigentriple satisfying the second-order necessary optimality conditions of \eqref{1.2}, while a point with $\nabla^{2}\Phi(\mathbf{u},\mathbf{v})\succ 0$ corresponds precisely to a nondegenerate local maximizer of \eqref{1.2} satisfying the strict second-order sufficient optimality conditions.
%%This equivalence provides the direct interpretation of the second-order convergence and local quadratic convergence results established in Section~3.
%\end{Remark}

\section{The trust-region Newton method and convergence}
In this section, we apply a classical trust-region Newton framework \cite{ms83,nw99} to the unconstrained problem \eqref{2.2} and analyze its convergence properties.

Let $\z=(\u^\top,\v^\top)^\top\in\mathbb{R}^{2n},~ \Phi(\mathbf z)=\Phi(\mathbf u,\mathbf v),~
\mathbf g(\mathbf z)=\nabla\Phi(\mathbf z)$, and $\mathbf H(\mathbf z)=\nabla^2\Phi(\mathbf z)$ as in \eqref{2.6}.

\subsection{The trust-region Newton method}

At iteration $k$, set ${\bf g}_k={\bf g}(\z_k)$, and ${\bf H}_k={\bf H}(\z_k)$. Consider the quadratic model
\begin{equation}\label{3.3}
m_k(\mathbf p)=\Phi(\mathbf z_k)+q_k(\mathbf p),
\qquad
q_k(\mathbf p)=\mathbf g_k^\top\mathbf p+
\frac12\mathbf p^\top\mathbf H_k\mathbf p.
\end{equation}

For a trust-region radius $\Delta_k>0$, the trial step \(\mathbf p_k\) is chosen as a global minimizer of
\begin{equation}\label{3.4}
\min_{\|{\bf p}\|\le\Delta_k}q_k({\bf p}).
\end{equation}
A global minimizer exists because $q_k$ is continuous and the feasible set is compact. Moreover, since $\mathbf H_k$ is symmetric, a feasible vector $\mathbf p_k$ is a global minimizer of \eqref{3.4} if and only if there exists $\mu_k\ge0$ such that
\begin{equation}\label{3.5}
\begin{aligned}
(\mathbf H_k+\mu_k{\mathbf I}_{2n})\mathbf p_k
=-\mathbf g_k,\\
\mathbf H_k+\mu_k{\mathbf I}_{2n}\succeq0,\\
\mu_k(\Delta_k-\|\mathbf p_k\|)=0.
\end{aligned}
\end{equation}
%In our implementation, the trust-region subproblem \eqref{3.4} is solved for its global minimizer by the Mor$\acute{e}$-Sorensen spectral method \cite{ms83}.
%The global solution of \eqref{3.4} is essential for the second-order stationarity analysis presented in the subsequent section. In a neighborhood of a nondegenerate local minimizer, the trust-region constraint eventually becomes inactive, so that the iteration reduces to the Newton method and achieves local Q-quadratic convergence.

The trust-region subproblem \eqref{3.4} is solved using a spectral method based on the eigendecomposition of ${\bf H}_k$, with the hard case handled by an appropriate correction in the eigenspace associated with the smallest eigenvalue; see \cite{nw99}. The resulting step is a global minimizer of \eqref{3.4} and satisfies the optimality conditions \eqref{3.5}.

%
%The global minimization of \eqref{3.4} yields the model-decrease estimates used in the convergence analysis below.

%To determine whether to accept the trial step, we compare the actual reduction in \(\Phi\) with the reduction predicted by the quadratic model through the ratio
Since $\mathbf{p}=\mathbf{0}$ is feasible for \eqref{3.4}, the global optimality of $\mathbf{p}_{k}$ gives $q_{k}(\mathbf{p}_{k})\le q_{k}(\mathbf{0})=0$. If $q_{k}(\mathbf{p}_{k})=0$, then $\mathbf{p}=\mathbf{0}$ is also a global minimizer of \eqref{3.4}. Since $\Delta_{k}>0$, the optimality conditions \eqref{3.5} yield $\mu_{k}=0$, and hence $\mathbf{g}_{k}=\mathbf{0}$ and $\mathbf{H}_{k}\succeq 0$. Consequently, whenever $\mathbf{g}_{k}\ne\mathbf{0}$ or $\lambda_{\min}(\mathbf{H}_{k})<0$, we have $q_{k}(\mathbf{p}_{k})<0$, so the ratio is well defined and given by
\begin{equation}\label{3.6}
\rho_k
=\frac{\Phi(\mathbf z_k)-\Phi(\mathbf z_k+\mathbf p_k)}
{-q_k(\mathbf p_k)}.
\end{equation}

Given \(0<\eta_0<\eta_1<\eta_2<1\) and \(0<\gamma_1<1<\gamma_2\), the iterate is updated by
\begin{equation}\label{3.7}
\mathbf z_{k+1}=
\begin{cases}
\mathbf z_k+\mathbf p_k,&\rho_k\geq\eta_0,\\
\mathbf z_k,&\rho_k<\eta_0,
\end{cases}
\end{equation}
and the trust-region radius is updated according to
\begin{equation}\label{3.8}
\Delta_{k+1}=
\begin{cases}
\gamma_1\Delta_k,&\rho_k<\eta_1,\\
\min\{\gamma_2\Delta_k,\Delta_{\max}\},&
\rho_k>\eta_2\ \text{and}\ \|\mathbf p_k\|=\Delta_k,\\
\Delta_k,&\text{otherwise}.
\end{cases}
\end{equation}

If $\rho_{k}\ge\eta_{0}$, the trial step $\mathbf{p}_{k}$ is accepted and iteration $k$ is called successful, otherwise, $\mathbf{p}_{k}$ is rejected and iteration $k$ is called unsuccessful. The complete procedure is summarized in Algorithm \ref{alg1}.
%The trial step is accepted if \(\rho_k\ge\eta_0\). The trust-region radius is reduced if \(\rho_k<\eta_1\), increased if \(\rho_k>\eta_2\) and $\|\mathbf p_k\|=\Delta_k$, and otherwise left unchanged. The complete procedure is given in Algorithm~\ref{alg1}.

\begin{algorithm}[ht]
\caption{Trust-region Newton method for the C-eigenvalue problem (TRN-C)}
\label{alg1}
\begin{algorithmic}
\Require $\mathcal A\neq\mathbf 0$, an initial point $\mathbf z_0\in\mathbb R^{2n}$ satisfying $\Phi(\mathbf z_0)<0$, parameters $0<\eta_0<\eta_1<\eta_2<1$, $0<\gamma_1<1<\gamma_2$, $0<\Delta_0\leq\Delta_{\max}$, and tolerances $\varepsilon_g,\varepsilon_H\geq0$.

\Ensure An approximate C-eigentriple $(\lambda_k,\mathbf x_k,\mathbf y_k)$.

\State \textbf{Step 1.} Set $k=0$.

\State \textbf{Step 2.} Compute $\mathbf g_k=\nabla\Phi(\mathbf z_k)$ and $\mathbf H_k=\nabla^2\Phi(\mathbf z_k)$.

\State \textbf{Step 3.} If $\|\mathbf g_k\|\leq\varepsilon_g$ and $\lambda_{\min}(H_k)\geq-\varepsilon_H$, go to Step 6.

\State \textbf{Step 4.} Compute a global minimizer $\mathbf p_k$ of \eqref{3.4} and the ratio $\rho_k$ in \eqref{3.6}.

\State \textbf{Step 5.} Update $\mathbf z_{k+1}$ and $\Delta_{k+1}$ according to \eqref{3.7}-\eqref{3.8}. Set $k\gets k+1$ and return to Step 2.

\State \textbf{Step 6.} Write $\mathbf z_k=(\mathbf u_k^\top,\mathbf v_k^\top)^\top$
       and return $\mathbf x_k = \frac{\mathbf u_k}{\|\mathbf u_k\|},~\mathbf y_k = \frac{\mathbf v_k}{\|\mathbf v_k\|}$, and $\lambda_k= \mathcal A\x_k\y_k\y_k$.
\end{algorithmic}
\end{algorithm}

\begin{Remark}\label{rem3.1}
By the acceptance rule \eqref{3.6}-\eqref{3.7}, the objective values satisfy $\Phi(\mathbf{z}_{k})\le \Phi(\mathbf{z}_{0})<0$ for all $k\ge 0$. Since $\Phi$ is continuous and $\Phi(\mathbf{0})=0$, the origin cannot be an accumulation point of $\{\mathbf{z}_{k}\}$. Moreover, $\Phi(\mathbf{u},\mathbf{0})=\|\mathbf{u}\|^{4}/4\ge 0$ and $\Phi(\mathbf{0},\mathbf{v})=\|\mathbf{v}\|^{4}/4\ge 0$, so both blocks of every iterate are nonzero and the normalization in Step~6 of Algorithm~\ref{alg1} is well defined.

For any unit vectors $\mathbf{x}_{0},\mathbf{y}_{0}\in\mathbb{R}^{n}$ with $c_{0}=\mathcal{A}\mathbf{x}_{0}\mathbf{y}_{0}\mathbf{y}_{0}>0$, the initial point
$\mathbf z_0=
c_0\left({\frac{x_0}{\sqrt3}}^\top,
{\sqrt{\frac{2}{3}}\y_0}^\top\right)^\top
$
satisfies $\Phi(\mathbf{z}_{0})=-c_{0}^{4}/12<0$. As in the proof of Theorem~\ref{th2.1}(iii), such a pair can be obtained by choosing a unit vector $\mathbf{y}_{0}$ with $\mathcal{A}\mathbf{y}_{0}\mathbf{y}_{0}\ne\mathbf{0}$ and setting
$\mathbf{x}_{0}=\frac{\mathcal{A}\mathbf{y}_{0}\mathbf{y}_{0}}{\|\mathcal{A}\mathbf{y}_{0}\mathbf{y}_{0}\|}$,
which yields $c_{0}=\|\mathcal{A}\mathbf{y}_{0}\mathbf{y}_{0}\|>0$.
\end{Remark}

%For a piezoelectric-type tensor $\mathcal{A}\in\mathbb{R}^{n\times n\times n}$, forming $\mathbf{B}(\mathbf{v}_{k})$ and $\mathbf{M}(\mathbf{u}_{k})$ in \eqref{2.6} requires $O(n^{3})$ operations, from which the gradient $\mathbf{g}_{k}$ is obtained in $O(n^{2})$ additional operations. Evaluating the trial objective value $\Phi(\mathbf{z}_{k}+\mathbf{p}_{k})$ and computing the eigendecomposition of the $2n\times 2n$ Hessian matrix $\mathbf{H}_{k}$ also cost $O(n^{3})$ operations. Thus, the dominant computational cost per iteration of Algorithm~\ref{alg1} is $O(n^{3})$ when a spectral trust-region solver is used.
%Thus \(\mathbf z_0=c_0\mathbf w_0\) provides a valid initial point for Algorithm \ref{alg1}. Moreover, since the accepted iterates satisfy
%$\Phi(\mathbf z_{k+1})\le\Phi(\mathbf z_k)$, this initialization ensures that
%$\Phi(\mathbf z_k)<0$ for all \(k\), thereby excluding convergence to the origin.

\subsection{First-order convergence analysis}
Throughout the convergence analysis, set $\varepsilon_g=\varepsilon_H=0$. If Algorithm \ref{alg1} terminates finitely, its final iterate is a nonzero second-order stationary point of $\Phi$. We therefore assume in what follows that Algorithm~\ref{alg1} generates an infinite sequence $\{\mathbf{z}_{k}\}$.
%An iteration is called successful if $\rho_k\geq\eta_0$, and unsuccessful otherwise.
\begin{lemma}\label{lem3.1}
The sublevel set $\mathcal{L}_{0}:=\{\mathbf{z}\in\mathbb{R}^{2n}:\Phi(\mathbf{z})\le\Phi(\mathbf{z}_{0})\}$ is compact, and the sequence $\{\mathbf{z}_{k}\}$ generated by Algorithm~1 satisfies $\mathbf{z}_{k}\in\mathcal{L}_{0}$ for all $k\ge 0$. In particular, $\{\mathbf{z}_{k}\}$ is bounded.
\end{lemma}
\proof Since $\Phi$ is continuous and coercive by Theorem~\ref{th2.1} (1), the sublevel set $\mathcal L_0$ is closed and bounded in $\mathbb R^{2n}$, and hence compact. At every successful iteration,
\[
\Phi(\mathbf z_k)-\Phi(\mathbf z_{k+1})
=\rho_k\big(-q_k(\mathbf p_k)\big)
\ge \eta_0\big(-q_k(\mathbf p_k)\big) > 0,
\]
whereas $\mathbf z_{k+1}=\mathbf z_k$ at every unsuccessful iteration. Thus $\Phi(\mathbf z_{k+1})\le\Phi(\mathbf z_k)$ for all $k\ge 0$, which implies $\Phi(\mathbf z_k)\le\Phi(\mathbf z_0)$ and hence $\mathbf z_k\in\mathcal L_0$ for all $k\ge 0$. Since $\mathcal L_0$ is compact, the sequence $\{\mathbf z_k\}$ is bounded.\qed

Set $R_0=\max_{\mathbf z\in\mathcal L_0}\|\mathbf z\|$ and $\mathcal K=\{\mathbf z\in\mathbb R^{2n}:\|\mathbf z\|\leq R_0+\Delta_{\max}\}$.
\begin{lemma}\label{lem3.2}
There exist constants $M_H,L_H>0$ such that, for all $\mathbf z,\mathbf w\in\mathcal K$,
\begin{equation}\label{3.9}
\|\mathbf H(\mathbf z)\|\le M_H,\quad
\|\mathbf g(\mathbf z)-\mathbf g(\mathbf w)\|
\le M_H\|\mathbf z-\mathbf w\|,\quad
\|\mathbf H(\mathbf z)-\mathbf H(\mathbf w)\|
\le L_H\|\mathbf z-\mathbf w\|.
\end{equation}
Moreover, for all $k\ge 0$ and every $\mathbf{p}\in\mathbb{R}^{2n}$ with $\|\mathbf{p}\|\le\Delta_{k}$,
\begin{equation}\label{l3.3}
\left|
\Phi(\z_k+{\bf p})-\Phi(\z_k)-q_k(\mathbf p)
\right|
\le
\frac{L_H}{6}\|{\bf p}\|^3.
\end{equation}
\end{lemma}
\proof Since $\Phi$ is a quartic polynomial, its Hessian $\mathbf{H}$ is continuously differentiable on $\mathbb{R}^{2n}$ and is therefore bounded and Lipschitz continuous on the compact convex ball $\mathcal{K}$. Thus, there exist constants $M_{H},L_{H}>0$ such that $\|\mathbf{H}(\mathbf{z})\|\le M_{H}$ and $\|\mathbf{H}(\mathbf{z})-\mathbf{H}(\mathbf{w})\|\le L_{H}\|\mathbf{z}-\mathbf{w}\|$ for all $\mathbf{z},\mathbf{w}\in\mathcal{K}$. By the convexity of $\mathcal{K}$ and the mean-value theorem,
\[
\|\mathbf{g}(\mathbf{z})-\mathbf{g}(\mathbf{w})\|
=\left\|\int_{0}^{1}\mathbf{H}\big(\mathbf{w}+t(\mathbf{z}-\mathbf{w})\big)(\mathbf{z}-\mathbf{w})\,dt\right\|
\le M_{H}\|\mathbf{z}-\mathbf{w}\|
\]
for all $\mathbf{z},\mathbf{w}\in\mathcal{K}$.

Next, by Lemma~\ref{lem3.1} and \eqref{3.8}, we have $\mathbf{z}_{k}\in\mathcal{L}_{0}$ and $\Delta_{k}\le\Delta_{\max}$ for all $k\ge 0$. Hence, for any $\mathbf{p}\in\mathbb{R}^{2n}$ with $\|\mathbf{p}\|\le\Delta_{k}$, we have $\mathbf{z}_k+t\mathbf{p}\in\mathcal{K}$ for all $t\in[0,1]$. Applying Taylor's theorem with integral remainder and using $\int_{0}^{1}(1-t)\,dt=\frac{1}{2}$ yields
\begin{align*}
\big|\Phi(\mathbf{z}_{k}+\mathbf{p})-\Phi(\mathbf{z}_{k})-q_{k}(\mathbf{p})\big|
&=\left|\int_{0}^{1}(1-t)\,\mathbf{p}^{\top}\big(\mathbf{H}(\mathbf{z}_{k}+t\mathbf{p})-\mathbf{H}_{k}\big)\mathbf{p}\,dt\right| \\
&\le\int_{0}^{1}(1-t)\|\mathbf{p}\|^{2}\|\mathbf{H}(\mathbf{z}_{k}+t\mathbf{p})-\mathbf{H}_{k}\|\,dt \\
&\le L_{H}\|\mathbf{p}\|^{3}\int_{0}^{1}t(1-t)\,dt
=\frac{L_{H}}{6}\|\mathbf{p}\|^{3},
\end{align*}\qed
We recall two standard bounds on the predicted reduction of a quadratic trust-region model (see, e.g., \cite[Chapter~4]{nw99}).
\begin{lemma}\label{lem3.3}
Let \({\bf p}_k\) be a global minimizer of the trust-region subproblem \eqref{3.4}. Then
\begin{equation}\label{l3.1}
-q_k(\mathbf p_k)
\ge
\frac12\|{\bf g}_k\|
\min
\left\{
\Delta_k,
\frac{\|{\bf g}_k\|}{\|{\bf H}_k\|}
\right\},
\end{equation}
where the minimum is taken to be $\Delta_{k}$ if $\mathbf{H}_{k}=\mathbf{0}$. Moreover, if
$\lambda_{\min}({\bf H}_k)<0$, then
\begin{equation}\label{l3.2}
-q_k(\mathbf p_k)\ge-\frac12\lambda_{\min}({\bf H}_k)\Delta_k^2.
\end{equation}
\end{lemma}
\proof If \(\mathbf g_k=\mathbf0\), then \eqref{l3.1} follows from
$q_k(\mathbf p_k)\le q_k(\mathbf 0)=0$. Otherwise, set
\[
\tau_k=\min\left\{\Delta_k,\frac{\|\mathbf g_k\|}{\|\mathbf H_k\|}\right\},
\qquad
\bar{\mathbf{p}}_{k}=-\tau_k\frac{\mathbf g_k}{\|\mathbf g_k\|}.
\]
Since $\bar{\mathbf{p}}_{k}$ is feasible for \eqref{3.4} and $\tau_{k}\|\mathbf{H}_{k}\|\le\|\mathbf{g}_{k}\|$, we have
\[
  q_{k}(\mathbf{p}_{k})
  \le q_{k}(\bar{\mathbf{p}}_{k})=-\tau_k\|\mathbf g_k\|+\frac{\tau_k^2}{2}\frac{\mathbf g_k^\top\mathbf H_k\mathbf g_k}{\|\mathbf g_k\|^2}
  \le -\tau_{k}\|\mathbf{g}_{k}\|
      +\frac{1}{2}\tau_{k}^{2}\|\mathbf{H}_{k}\|
  \le -\frac{1}{2}\tau_{k}\|\mathbf{g}_{k}\|,
\]
which proves \eqref{l3.1}.

If $\lambda_{\min}(\mathbf H_k)<0$, choose a corresponding unit eigenvector $\mathbf{d}_{k}$ such that $\mathbf{g}_{k}^{\top}\mathbf{d}_{k}\le 0$. Since $\Delta_{k}\mathbf{d}_{k}$ is feasible for \eqref{3.4}, we obtain
\[
  q_{k}(\mathbf{p}_{k})
  \le q_{k}(\Delta_{k}\mathbf{d}_{k})
  = \Delta_{k}\mathbf{g}_{k}^{\top}\mathbf{d}_{k}
    +\frac{1}{2}\lambda_{\min}(\mathbf{H}_{k})\Delta_{k}^{2}
  \le \frac{1}{2}\lambda_{\min}(\mathbf{H}_{k})\Delta_{k}^{2},
\]
which gives \eqref{l3.2}.
\qed
\begin{lemma}\label{lem3.4}
Suppose that Algorithm~\ref{alg1} generates an infinite sequence $\{\mathbf z_k\}$. Then
\begin{equation}\label{3.11}
\liminf_{k\to\infty}\|\mathbf g_k\|=0.
\end{equation}

%Suppose that there exist $\epsilon>0$ and an index $k_0$ such that \(\|{\bf g}_k\|\ge \epsilon\) for all \(k\ge k_0\). Then there exists $\underline{\Delta}>0$ such that
%$\Delta_k\ge\underline{\Delta}$ for all $k\ge k_0$.
\end{lemma}
\proof Suppose, to the contrary, that there exist $\epsilon>0$ and an integer $k_{0}\ge 0$ such that $\|\mathbf{g}_{k}\|\ge\epsilon$ for all $k\ge k_{0}$. Let $M_{H}$ and $L_{H}$ be as in Lemma~\ref{lem3.2}, and choose
\[
0<\delta<\min\left\{\frac{\epsilon}{M_{H}},\;\sqrt{\frac{3\epsilon(1-\eta_{2})}{L_{H}}},\;\Delta_{\max}\right\}.
\]

Since $\|\mathbf{H}_{k}\|\le M_{H}$ by Lemma~3.2, for any $k\ge k_{0}$ with $\Delta_{k}\le\delta$ we have $\Delta_{k}<\frac{\epsilon}{M_{H}}\le\frac{\|\mathbf{g}_{k}\|}{\|\mathbf{H}_{k}\|}$ (with the convention of Lemma~\ref{lem3.3} when $\mathbf{H}_{k}=\mathbf{0}$), and hence \eqref{l3.1} yields $-q_{k}(\mathbf{p}_{k})\ge\frac{1}{2}\epsilon\Delta_{k}$. Combining this with \eqref{3.6}, \eqref{l3.3}, and $\|\mathbf{p}_{k}\|\le\Delta_{k}$ gives
\[
|1-\rho_{k}|
=\frac{\big|\Phi(\mathbf{z}_{k}+\mathbf{p}_{k})-\Phi(\mathbf{z}_{k})-q_{k}(\mathbf{p}_{k})\big|}{-q_{k}(\mathbf{p}_{k})}
\le\frac{L_{H}\|\mathbf{p}_{k}\|^{3}}{6(-q_{k}(\mathbf{p}_{k}))}
\le\frac{L_{H}}{3\epsilon}\Delta_{k}^{2}
<1-\eta_{2}.
\]
Thus $\rho_{k}>\eta_{2}>\eta_{1}$, and the radius update rule \eqref{3.8} implies $\Delta_{k+1}\ge\Delta_{k}$ whenever $\Delta_{k}\le\delta$.

On the other hand, if $\Delta_{k}>\delta$, then \eqref{3.8} always ensures $\Delta_{k+1}\ge\gamma_{1}\Delta_{k}>\gamma_{1}\delta$. It follows by induction that
\[
\Delta_{k}\ge\min\{\Delta_{k_{0}},\gamma_{1}\delta\}=:\underline{\Delta}>0
\qquad\text{for all }k\ge k_{0}.
\]
Using \eqref{l3.1} and $\|\mathbf{H}_{k}\|\le M_{H}$, we obtain
\[
-q_{k}(\mathbf{p}_{k})
\ge\frac{\epsilon}{2}\min\left\{\underline{\Delta},\frac{\epsilon}{M_{H}}\right\}
=:d_{\epsilon}>0
\qquad\text{for all }k\ge k_{0}.
\]
Consequently, at every successful iteration $k\ge k_{0}$,
\[
\Phi(\mathbf{z}_{k})-\Phi(\mathbf{z}_{k+1})
=\rho_{k}\big(-q_{k}(\mathbf{p}_{k})\big)
\ge\eta_{0}d_{\epsilon}>0.
\]

Since $\{\Phi(\mathbf{z}_{k})\}$ is nonincreasing and bounded below by Theorem~\ref{th2.1} (1), only finitely many iterations can be successful. Therefore, iteration $k$ is unsuccessful (so $\rho_{k}<\eta_{0}<\eta_{1}$) for all sufficiently large $k$, which by \eqref{3.8} implies $\Delta_{k+1}=\gamma_{1}\Delta_{k}$ and hence $\Delta_{k}\to 0$. This contradicts $\Delta_{k}\ge\underline{\Delta}>0$, proving \eqref{3.11}.\qed
%We next show that $\|\mathbf p_k\|=\Delta_k$. Suppose, to the contrary, that \(\|\mathbf p_k\|<\Delta_k\). Since \(\mathbf p_k\) is an interior minimizer of the quadratic model, it satisfies
%\[
%\mathbf g_k+\mathbf H_k\mathbf p_k=\mathbf0.
%\]
%Hence, $\|{\bf g}_k\|\leq\|{\bf H}_k\|\|{\bf p}_k\|<M_H\Delta_k<\epsilon$,
%contradicting the assumption \(\|\mathbf g_k\|\ge\epsilon\). Therefore,
%\[
%\|\mathbf p_k\|=\Delta_k.
%\]
%It follows from the trust-region update rule that whenever \(\Delta_k\le\delta\),
%\[
%\Delta_{k+1}
%=
%\min\{\gamma_2\Delta_k,\Delta_{\max}\}
%\ge\Delta_k.
%\]

\bt\label{th3.1}
Suppose that Algorithm~\ref{alg1} generates an infinite sequence $\{\mathbf z_k\}$. Then
\[
\lim_{k\to\infty}\|{\bf g}_k\|=0.
\]
\et
\proof
Suppose, to the contrary, that $\limsup_{k\to\infty}\|\mathbf{g}_{k}\|>0$. Together with \eqref{3.11}, this implies that there exist $\epsilon>0$ and sequences of indices $\{s_{j}\}$ and $\{t_{j}\}$, with $s_{j}<t_{j}$ and $s_{j}\to\infty$, such that for all $j\ge 1$,
\[
  \|\mathbf{g}_{s_{j}}\|\ge 2\epsilon,
  \qquad
  \|\mathbf{g}_{t_{j}}\|\le\epsilon,
  \qquad
  \|\mathbf{g}_{k}\|>\epsilon \quad \text{for all } s_{j}\le k<t_{j}.
\]
For $s_{j}\le k<t_{j}$, using \eqref{l3.1}, $\|\mathbf{H}_{k}\|\le M_{H}$, and $\|\mathbf{p}_{k}\|\le\Delta_{k}\le\Delta_{\max}$ yields
\[
  -q_{k}(\mathbf{p}_{k})
  \ge\frac{\epsilon}{2}\min\left\{\Delta_{k},\,\frac{\epsilon}{M_{H}}\right\}
  \ge\frac{\epsilon}{2}\min\left\{1,\,\frac{\epsilon}{M_{H}\Delta_{\max}}\right\}\Delta_{k}
  \ge c_{\epsilon}\|\mathbf{p}_{k}\|,
\]
where $c_{\epsilon}:=\frac{\epsilon}{2}\min\{1,\,\epsilon/(M_{H}\Delta_{\max})\}>0$ is independent of $k$ and $j$. At every successful iteration with $s_{j}\le k<t_{j}$, we have $\mathbf{z}_{k+1}=\mathbf{z}_{k}+\mathbf{p}_{k}$ and $\rho_{k}\ge\eta_{0}$, so
\[
  \Phi(\mathbf{z}_{k})-\Phi(\mathbf{z}_{k+1})
  \ge\eta_{0}\big(-q_{k}(\mathbf{p}_{k})\big)
  \ge\eta_{0}c_{\epsilon}\|\mathbf{z}_{k+1}-\mathbf{z}_{k}\|.
\]

Since $\mathbf{z}_{k+1}=\mathbf{z}_{k}$ at every unsuccessful iteration, the inequality $\Phi(\mathbf{z}_{k})-\Phi(\mathbf{z}_{k+1})\ge\eta_{0}c_{\epsilon}\|\mathbf{z}_{k+1}-\mathbf{z}_{k}\|$ holds for all $s_{j}\le k<t_{j}$. Summing over $k=s_{j},\dots,t_{j}-1$ gives
\[
  \eta_{0}c_{\epsilon}\sum_{k=s_{j}}^{t_{j}-1}\|\mathbf{z}_{k+1}-\mathbf{z}_{k}\|
  \le\Phi(\mathbf{z}_{s_{j}})-\Phi(\mathbf{z}_{t_{j}}).
\]
Since $\{\Phi(\mathbf{z}_{k})\}$ is nonincreasing and bounded below, it converges, and hence $\Phi(\mathbf{z}_{s_{j}})-\Phi(\mathbf{z}_{t_{j}})\to 0$ as $j\to\infty$. Consequently,
\[
  \|\mathbf{z}_{s_{j}}-\mathbf{z}_{t_{j}}\|
  \le\sum_{k=s_{j}}^{t_{j}-1}\|\mathbf{z}_{k+1}-\mathbf{z}_{k}\|
  \to 0
  \qquad\text{as } j\to\infty.
\]

Since $\mathbf{z}_{s_{j}},\mathbf{z}_{t_{j}}\in\mathcal{L}_{0}\subset\mathcal{K}$ by Lemma~3.1, the Lipschitz continuity of $\mathbf{g}$ in Lemma~3.2 yields
\[
  \|\mathbf{g}_{s_{j}}-\mathbf{g}_{t_{j}}\|
  \le M_{H}\|\mathbf{z}_{s_{j}}-\mathbf{z}_{t_{j}}\|
  \to 0
  \qquad\text{as } j\to\infty.
\]
However, $\|\mathbf{g}_{s_{j}}-\mathbf{g}_{t_{j}}\|\ge\|\mathbf{g}_{s_{j}}\|-\|\mathbf{g}_{t_{j}}\|\ge\epsilon$ for all $j\ge 1$, a contradiction. Therefore, $\lim_{k\to\infty}\|\mathbf{g}_{k}\|=0$.\qed

The following corollary connects the gradient convergence in Theorem~\ref{th3.1} with the C-eigenvalue equations \eqref{1.1}. For a scalar $\lambda$ and unit vectors $\mathbf{x},\mathbf{y}\in\mathbb{R}^{n}$, define
\begin{equation}
\operatorname{Res}_{C}(\lambda,\mathbf{x},\mathbf{y})= \bigl(\|\mathcal{A}\mathbf{y}\mathbf{y}-\lambda\mathbf{x}\|^{2}
+ \|\mathbf{x}\mathcal{A}\mathbf{y}-\lambda\mathbf{y}\|^{2}\bigr)^{1/2}.
\end{equation}

\begin{corollary}\label{co3.1}
Suppose that Algorithm \ref{alg1} generates an infinite sequence $\{\mathbf z_k\}$ with $\Phi(\mathbf z_0)<0$. Let $\mathbf z_k=({{\bf u}_k}^\top,{{\bf v}_k}^\top)^\top$, $\mathbf{x}_{k}=\mathbf{u}_{k}/\|\mathbf{u}_{k}\|$, $\mathbf{y}_{k}=\mathbf{v}_{k}/\|\mathbf{v}_{k}\|$, $\lambda_k=\mathcal A\mathbf x_k\mathbf y_k\mathbf y_k$
and $\nu_k=\|\mathbf z_k\|$. Then the following statements hold.

(1) The objective values converge to a limit $\Phi_{\infty}<0$, and there is a positive C-eigenvalue $\lambda_{\infty}$ of $\mathcal{A}$ such that
\begin{equation}\label{3.12}
  \lim_{k\to\infty}\lambda_{k}
  =\lim_{k\to\infty}\nu_{k}
  =\lambda_{\infty}=(-12\Phi_{\infty})^{1/4},
\end{equation}
together with $\|\mathbf{u}_{k}\|\to\lambda_{\infty}/\sqrt{3}$ and $\|\mathbf{v}_{k}\|\to\sqrt{2/3}\,\lambda_{\infty}$. For every accumulation point $\mathbf{z}_{*}=(\mathbf{u}_{*}^{\top},\mathbf{v}_{*}^{\top})^{\top}$ of $\{\mathbf{z}_{k}\}$, $\mathbf{u}_{*}/\|\mathbf{u}_{*}\|$ and $\mathbf{v}_{*}/\|\mathbf{v}_{*}\|$ are corresponding C-eigenvectors.

(2) Let $\operatorname{Res}_{C}^{(k)}=\operatorname{Res}_{C}(\lambda_{k},\mathbf{x}_{k},\mathbf{y}_{k})$. There exists a constant $C>0$ such that
\begin{equation}\label{3.13}
  \operatorname{Res}_{C}^{(k)}\le C\|\mathbf{g}_{k}\|
  \qquad\text{for all }k\ge 0.
\end{equation}

(3) There exists a constant $C_{b}>0$ such that
\begin{equation}\label{3.14}
  \bigl|\,\|\mathbf{v}_{k}\|^{2}-2\|\mathbf{u}_{k}\|^{2}\,\bigr|
  \le C_{b}\|\mathbf{g}_{k}\|
  \qquad\text{for all }k\ge 0.
\end{equation}
In particular, both \eqref{3.13} and \eqref{3.14} tend to zero as $k\to\infty$.
\end{corollary}

\proof By Lemma \ref{lem3.1}, $\mathbf{z}_{k}\in\mathcal{L}_{0}$ for all $k\ge 0$, where $\mathcal{L}_{0}$ is compact. Since $\Phi(\mathbf{z}_{0})<0$ whereas $\Phi(\mathbf{u},\mathbf{0})\ge 0$ and $\Phi(\mathbf{0},\mathbf{v})\ge 0$, we have
\begin{equation}\label{c3.16}
  m_{0}:=\min_{(\mathbf{u},\mathbf{v})\in\mathcal{L}_{0}}
       \min\{\|\mathbf{u}\|,\|\mathbf{v}\|\}>0.
\end{equation}
(1) Since $\{\Phi(\mathbf{z}_{k})\}$ is nonincreasing and bounded below, it converges to a limit $\Phi_{\infty}\le\Phi(\mathbf{z}_{0})<0$. From \eqref{2.2} and \eqref{2.3}, a direct calculation gives
\begin{equation}\label{3.17}
  \nu_{k}^{4}=4\mathbf{z}_{k}^{\top}\mathbf{g}_{k}-12\Phi(\mathbf{z}_{k}).
\end{equation}
Since $\{\mathbf{z}_{k}\}$ is bounded and $\mathbf{g}_{k}\to\mathbf{0}$ by Theorem~\ref{th3.1}, it follows from \eqref{3.17} that
\[
  \lim_{k\to\infty}\nu_{k}=(-12\Phi_{\infty})^{1/4}=:\lambda_{\infty}>0.
\]

Because $\{\mathbf{z}_{k}\}$ is bounded, it has at least one accumulation point. For any accumulation point $\mathbf{z}_{*}=(\mathbf{u}_{*}^{\top},\mathbf{v}_{*}^{\top})^{\top}$ of $\{\mathbf{z}_{k}\}$, Theorem~\ref{th3.1}, the continuity of $\nabla\Phi$, and $\nu_{k}\to\lambda_{\infty}$ yield $\nabla\Phi(\mathbf{z}_{*})=\mathbf{0}$ and $\|\mathbf{z}_{*}\|=\lambda_{\infty}>0$. Hence Theorem~\ref{th2.1}(2) implies that $\lambda_{\infty}$ is a positive C-eigenvalue of $\mathcal{A}$ with corresponding C-eigenvectors $\mathbf{u}_{*}/\|\mathbf{u}_{*}\|$ and $\mathbf{v}_{*}/\|\mathbf{v}_{*}\|$.

To show that $\lambda_{k}\to\lambda_{\infty}$, note from \eqref{2.2} and $\Phi_{\infty}=-\lambda_{\infty}^{4}/12$ that
\[
  \frac{\sqrt{3}}{2}\mathcal{A}\mathbf{u}_{k}\mathbf{v}_{k}\mathbf{v}_{k}
  =\frac{1}{4}\nu_{k}^{4}-\Phi(\mathbf{z}_{k})
  \to\frac{1}{3}\lambda_{\infty}^{4}.
\]
Taking inner products of \eqref{2.3} with $\mathbf{u}_{k}$ and $\mathbf{v}_{k}$, respectively, and using the boundedness of $\{\mathbf{z}_{k}\}$ together with $\mathbf{g}_{k}\to\mathbf{0}$ gives
\begin{equation}\label{co1}
\begin{aligned}
  \nu_{k}^{2}\|\mathbf{u}_{k}\|^{2}
  =\frac{\sqrt{3}}{2}\mathcal{A}\mathbf{u}_{k}\mathbf{v}_{k}\mathbf{v}_{k}
   +\mathbf{u}_{k}^{\top}\nabla_{\mathbf{u}}\Phi(\mathbf{u}_{k},\mathbf{v}_{k})
  \to\frac{1}{3}\lambda_{\infty}^{4},\\
  \nu_{k}^{2}\|\mathbf{v}_{k}\|^{2}
  =\sqrt{3}\mathcal{A}\mathbf{u}_{k}\mathbf{v}_{k}\mathbf{v}_{k}
   +\mathbf{v}_{k}^{\top}\nabla_{\mathbf{v}}\Phi(\mathbf{u}_{k},\mathbf{v}_{k})
  \to\frac{2}{3}\lambda_{\infty}^{4}.
\end{aligned}
\end{equation}
Since $\nu_{k}^{2}\to\lambda_{\infty}^{2}>0$, dividing by $\nu_{k}^{2}$ yields $\|\mathbf{u}_{k}\|\to\lambda_{\infty}/\sqrt{3}$ and $\|\mathbf{v}_{k}\|\to\sqrt{2/3}\,\lambda_{\infty}$. Consequently,
\[
  \lambda_{k}
  =\frac{\mathcal{A}\mathbf{u}_{k}\mathbf{v}_{k}\mathbf{v}_{k}}{\|\mathbf{u}_{k}\|\,\|\mathbf{v}_{k}\|^{2}}
  \to\frac{\frac{2}{3\sqrt{3}}\lambda_{\infty}^{4}}{\frac{\lambda_{\infty}}{\sqrt{3}}\cdot\frac{2}{3}\lambda_{\infty}^{2}}
  =\lambda_{\infty},
\]
which completes the proof of \eqref{3.12}.

(2) For any unit vector $\mathbf{w}\in\mathbb{R}^{n}$, define the orthogonal projection $\mathbf{P}_{\mathbf{w}}=\mathbf{I}_{n}-\mathbf{w}\mathbf{w}^{\top}$. Since $\mathbf{P}_{\mathbf{x}_{k}}\mathbf{u}_{k}=\mathbf{0}$ and $\mathbf{P}_{\mathbf{y}_{k}}\mathbf{v}_{k}=\mathbf{0}$, projecting \eqref{2.3} yields
\[
\begin{aligned}
  \mathcal{A}\mathbf{y}_{k}\mathbf{y}_{k}-\lambda_{k}\mathbf{x}_{k}
  &= -\frac{2}{\sqrt{3}\,\|\mathbf{v}_{k}\|^{2}}\mathbf{P}_{\mathbf{x}_{k}}\nabla_{\mathbf{u}}\Phi(\mathbf{u}_{k},\mathbf{v}_{k}),\\
  \mathbf{x}_{k}\mathcal{A}\mathbf{y}_{k}-\lambda_{k}\mathbf{y}_{k}
  &= -\frac{1}{\sqrt{3}\,\|\mathbf{u}_{k}\|\,\|\mathbf{v}_{k}\|}\mathbf{P}_{\mathbf{y}_{k}}\nabla_{\mathbf{v}}\Phi(\mathbf{u}_{k},\mathbf{v}_{k}).
\end{aligned}
\]

Since $\|\mathbf P_{\x_k}\|\leq1$ and $\|\mathbf P_{\y_k}\|\leq1$, and $\|\nabla_{\mathbf{u}}\Phi(\mathbf{u}_{k},\mathbf{v}_{k})\|^{2}+\|\nabla_{\mathbf{v}}\Phi(\mathbf{u}_{k},\mathbf{v}_{k})\|^{2}=\|\mathbf{g}_{k}\|^{2}$, it follows from \eqref{c3.16} that \eqref{3.13} holds with $C=2/(\sqrt{3}\,m_{0}^{2})$.

(3) By \eqref{co1}, it holds that
\[
  \nu_{k}^{2}\bigl(2\|\mathbf{u}_{k}\|^{2}-\|\mathbf{v}_{k}\|^{2}\bigr)
  = 2\mathbf{u}_{k}^{\top}\nabla_{\mathbf{u}}\Phi(\mathbf{u}_{k},\mathbf{v}_{k})
    -\mathbf{v}_{k}^{\top}\nabla_{\mathbf{v}}\Phi(\mathbf{u}_{k},\mathbf{v}_{k})
  = \begin{pmatrix}2\mathbf{u}_{k}\\ -\mathbf{v}_{k}\end{pmatrix}^{\!\top}\mathbf{g}_{k}.
\]
By the Cauchy-Schwarz inequality and \eqref{c3.16},
\[
\begin{aligned}
\left|\|\mathbf v_k\|^2-2\|\mathbf u_k\|^2\right|
\le\frac{\sqrt{4\|\mathbf u_k\|^2+\|\mathbf v_k\|^2}}{\|\mathbf z_k\|^2}\|\mathbf g_k\|
&\le\frac{2}{\|\mathbf z_k\|}\|\mathbf g_k\|\le\frac{2}{r_0}\|\mathbf g_k\|.
\end{aligned}
\]
Since $\nu_{k}\ge\|\mathbf{u}_{k}\|\ge m_{0}$, \eqref{3.14} follows with $C_{b}=2/m_{0}$.

Both quantities in \eqref{3.13} and \eqref{3.14} therefore tend to zero by Theorem~\ref{th3.1}.\qed

\begin{Remark}\label{rem3.2}
If $\nu_{k}=\|\mathbf{z}_{k}\|$ is used in place of $\lambda_{k}$,the corresponding residual satisfies
\[
  \bigl(\|\mathcal{A}\mathbf{y}_{k}\mathbf{y}_{k}-\nu_{k}\mathbf{x}_{k}\|^{2}
    +\|\mathbf{x}_{k}\mathcal{A}\mathbf{y}_{k}-\nu_{k}\mathbf{y}_{k}\|^{2}\bigr)^{1/2}
  =\Bigl(\bigl(\mathrm{Res}_{C}^{(k)}\bigr)^{2}+2(\nu_{k}-\lambda_{k})^{2}\Bigr)^{1/2}\to 0.
\]
Thus, both eigenvalue estimates $\lambda_{k}$ and $\nu_{k}$ are asymptotically consistent with the original C-eigenvalue equations \eqref{1.1}.
%However, Corollary~\ref{co3.1} does not establish convergence of the entire vector sequence $\{\mathbf{z}_{k}\}$ or guarantee that $\lambda_{\infty}=\lambda_{C}^{*}$ (which, by Theorem~\ref{th2.1}(3), holds if and only if $\Phi_{\infty}=\Phi_{\min}$).
%Corollary \ref{co3.1} also implies $\|\mathbf u_k\|\rightarrow\frac{\lambda_\infty}{\sqrt3},~\|\mathbf v_k\|\rightarrow\sqrt{\frac23}\lambda_\infty$. Furthermore, if $\nu_k=\|\mathbf z_k\|$ is used in place of $\lambda_k$, the corresponding residual satisfies
%\[
%\left(\|\mathcal A\mathbf y_k\mathbf y_k-\nu_k\mathbf x_k\|^2+\|\mathbf x_k\mathcal A\mathbf y_k-\nu_k\mathbf y_k\|^2\right)^{1/2}\le \mathrm{Res}_{C}^{(k)}+\sqrt2\,|\nu_k-\lambda_k|\to 0.
%\]
%Thus, both eigenvalue estimates are asymptotically consistent with the original $C$-eigenvalue equations \eqref{1.1}. However, Corollary \ref{co3.1} does not establish convergence of the entire vector sequence $\{\mathbf z_k\}$ or guarantee that $\lambda_\infty=\lambda_C^*$.
\end{Remark}

\subsection{Second-order stationarity}
The negative-curvature decrease guaranteed by the global minimization of the trust-region subproblem enables us to establish second-order stationarity of every accumulation point.
\bt\label{th3.2}
Suppose that Algorithm \ref{alg1} generates an infinite sequence $\{\mathbf z_k\}$.  Then every accumulation point $\mathbf z_*$ of $\{\mathbf{z}_{k}\}$ satisfies
\begin{equation}\label{3.19}
\nabla\Phi(\mathbf z_*)=\mathbf 0,
\qquad
\nabla^2\Phi(\mathbf z_*)\succeq\mathbf 0.
\end{equation}
\et
\proof The first equality follows from Theorem~\ref{th3.1} and the continuity of $\nabla\Phi$. Suppose, to the contrary, that an accumulation point $\mathbf{z}_{*}$ satisfies $\lambda_{\min}(\mathbf{H}(\mathbf{z}_{*}))<0$. By the continuity of $\mathbf{H}$, there exist $r,\delta>0$ such that
\[
  \lambda_{\min}(\mathbf{H}(\mathbf{z}))\le -\delta
  \qquad\text{for all }\mathbf{z}\in\mathcal{U}:=B(\mathbf{z}_{*},r):=\{\mathbf{z}\in\mathbb{R}^{2n}:\|\mathbf{z}-\mathbf{z}_{*}\|<r\}.
\]
For every $k\ge 0$ with $\mathbf{z}_{k}\in\mathcal{U}$, \eqref{l3.2} of Lemma~3.3 gives
\begin{equation}\label{3.20}
  -q_{k}(\mathbf{p}_{k})\ge\frac{\delta}{2}\Delta_{k}^{2}.
\end{equation}
Combining \eqref{3.20} with \eqref{3.6}, \eqref{l3.3}, and $\|\mathbf{p}_{k}\|\le\Delta_{k}$ yields
\begin{equation}\label{3.21}
  |1-\rho_{k}|
  \le\frac{L_{H}\Delta_{k}^{3}/6}{\delta\Delta_{k}^{2}/2}
  =\frac{L_{H}}{3\delta}\Delta_{k}.
\end{equation}
Moreover, the optimality conditions \eqref{3.5} imply $\mu_{k}\ge -\lambda_{\min}(\mathbf{H}_{k})\ge\delta>0$, and hence $\|\mathbf{p}_{k}\|=\Delta_{k}$. Choose
\[
  0<\bar{\Delta}
  <\min\left\{\frac{3\delta(1-\eta_{2})}{L_{H}},\;\frac{\Delta_{\max}}{\gamma_{2}}\right\}.
\]
Whenever $\mathbf{z}_{k}\in\mathcal{U}$ and $\Delta_{k}\le\bar{\Delta}$, it follows from \eqref{3.21} that $\rho_{k}>\eta_{2}>\eta_{0}$ (so iteration $k$ is successful), and since $\|\mathbf{p}_{k}\|=\Delta_{k}$ and $\gamma_{2}\Delta_{k}<\Delta_{\max}$, the radius update rule \eqref{3.8} yields $\Delta_{k+1}=\gamma_{2}\Delta_{k}$. In addition, by \eqref{3.20}, every successful iteration $k$ with $\mathbf{z}_{k}\in\mathcal{U}$ satisfies
\begin{equation}\label{3.22}
  \Phi(\mathbf{z}_{k})-\Phi(\mathbf{z}_{k+1})
  \ge\frac{\eta_{0}\delta}{2}\Delta_{k}^{2}.
\end{equation}

Let $\mathcal{U}_{1}=B(\mathbf{z}_{*},r/2)$, and choose $\tau>0$ such that
\[
  \gamma_{2}\tau<\bar{\Delta},
  \qquad
  \frac{\gamma_{2}\tau}{\gamma_{2}-1}<\frac{r}{2}.
\]
We claim that whenever $\mathbf{z}_{k}\in\mathcal{U}_{1}$, there exists a successful iteration $i\ge k$ with $\mathbf{z}_{i}\in\mathcal{U}$ and $\Delta_{i}\ge\gamma_{1}\tau$.

Case 1: $\Delta_{k}\ge\tau$. Before the first successful iteration at or after $k$, the iterate remains fixed at $\mathbf{z}_{k}\in\mathcal{U}_{1}\subset\mathcal{U}$, and each unsuccessful iteration satisfies $\rho_{l}<\eta_{0}<\eta_{1}$ and therefore sets $\Delta_{l+1}=\gamma_{1}\Delta_{l}$. If a successful iteration $i\ge k$ occurs while $\Delta_{i}\ge\tau$, the claim holds since $\mathbf{z}_{i}=\mathbf{z}_{k}\in\mathcal{U}$ and $\Delta_{i}\ge\tau>\gamma_{1}\tau$. Otherwise, repeated contraction by $\gamma_{1}\in(0,1)$ produces a first index $i>k$ at which $\Delta_{i}<\tau$. At this index,
\[
  \mathbf{z}_{i}=\mathbf{z}_{k}\in\mathcal{U}_{1}\subset\mathcal{U},
  \qquad
  \gamma_{1}\tau\le\Delta_{i}=\gamma_{1}\Delta_{i-1}<\tau<\bar{\Delta}.
\]
By \eqref{3.21}, we have $\rho_{i}>\eta_{2}>\eta_{0}$, so iteration $i$ is successful.

Case 2: $\Delta_{k}<\tau$. As long as $\mathbf{z}_{l}\in\mathcal{U}$ and $\Delta_{l}<\tau<\bar{\Delta}$, iteration $l$ is successful with $\mathbf{z}_{l+1}=\mathbf{z}_{l}+\mathbf{p}_{l}$, $\|\mathbf{p}_{l}\|=\Delta_{l}$, and $\Delta_{l+1}=\gamma_{2}\Delta_{l}$. Since $\gamma_{2}>1$ and $\Delta_{k}>0$, the radius grows geometrically and cannot stay below $\tau$ indefinitely, thus there exists a first index $i>k$ for which either $\mathbf{z}_{i}\notin\mathcal{U}$ or $\Delta_{i}\ge\tau$. For every $l\in\{k,\dots,i-1\}$, we have $\mathbf{z}_{l}\in\mathcal{U}$ and $\Delta_{l}<\tau$, so $\|\mathbf{z}_{l+1}-\mathbf{z}_{l}\|=\Delta_{l}$ and $\Delta_{l+1}=\gamma_{2}\Delta_{l}$. In particular, $\Delta_{i}=\gamma_{2}\Delta_{i-1}<\gamma_{2}\tau$ and
\[
  \|\mathbf{z}_{i}-\mathbf{z}_{k}\|
  \le\sum_{l=k}^{i-1}\Delta_{l}
  =\frac{\Delta_{i}-\Delta_{k}}{\gamma_{2}-1}
  <\frac{\gamma_{2}\tau}{\gamma_{2}-1}
  <\frac{r}{2}.
\]
Since $\mathbf{z}_{k}\in\mathcal{U}_{1}$, the triangle inequality gives
\[
  \|\mathbf{z}_{i}-\mathbf{z}_{*}\|
  \le\|\mathbf{z}_{i}-\mathbf{z}_{k}\|+\|\mathbf{z}_{k}-\mathbf{z}_{*}\|
  <r,
\]
and thus $\mathbf{z}_{i}\in\mathcal{U}$. By the definition of $i$, we must have $\tau\le\Delta_{i}<\gamma_{2}\tau<\bar{\Delta}$. Applying \eqref{3.21} yields $\rho_{i}>\eta_{2}>\eta_{0}$, so iteration $i$ is successful with $\Delta_{i}\ge\tau>\gamma_{1}\tau$.

In either case, \eqref{3.22} yields a successful iteration $i\ge k$ such that
\[
  \Phi(\mathbf{z}_{i})-\Phi(\mathbf{z}_{i+1})
  \ge\frac{\eta_{0}\delta\gamma_{1}^{2}\tau^{2}}{2}
  =:c>0.
\]
Since $\mathbf{z}_{*}$ is an accumulation point of $\{\mathbf{z}_{k}\}$, there exists a subsequence $\{\mathbf{z}_{k_{j}}\}$ with $k_{j}\to\infty$ and $\mathbf{z}_{k_{j}}\to\mathbf{z}_{*}$. For all sufficiently large $j$, we have $\mathbf{z}_{k_{j}}\in\mathcal{U}_{1}$, so there exists $i_{j}\ge k_{j}$ with $\Phi(\mathbf{z}_{i_{j}})-\Phi(\mathbf{z}_{i_{j}+1})\ge c>0$. On the other hand, $\{\Phi(\mathbf{z}_{k})\}$ is nonincreasing and bounded below, so it converges, since $i_{j}\ge k_{j}\to\infty$, we have $\Phi(\mathbf{z}_{i_{j}})-\Phi(\mathbf{z}_{i_{j}+1})\to 0$, a contradiction. Therefore, $\lambda_{\min}(\mathbf{H}(\mathbf{z}_{*}))\ge 0$, which establishes \eqref{3.19}.\qed

By Remark~\ref{rem3.1}, Theorem~\ref{th2.1}(2), and Proposition~\ref{prop1}, when $\Phi(\mathbf{z}_{0})<0$, each accumulation point yields a positive C-eigentriple satisfying the second-order necessary optimality condition of \eqref{1.2}.
\subsection{Local quadratic convergence}
By Proposition~\ref{prop1}, the positive-definiteness assumption on the Hessian of $\Phi$ at a nonzero stationary point is equivalent to the strict second-order sufficient optimality condition of \eqref{1.2} at the corresponding positive C-eigentriple. We next establish local Q-quadratic convergence under this nondegeneracy condition.

\begin{theorem}\label{th3.3}
Suppose that Algorithm \ref{alg1} generates an infinite sequence
$\{\mathbf z_k\}$ with $\Phi(\mathbf z_0)<0$.
Let $\mathbf z_*$ be an accumulation point satisfying $\mathbf H_*=\nabla^2\Phi(\mathbf z_*)\succ0$, and denote $\kappa=\lambda_{\min}(\mathbf H_*)>0$. Then $\mathbf z_k\to\mathbf z_*$ and $\rho_k\to1$. Moreover, for all sufficiently large $k$,
\begin{equation}\label{3.19}
\mathbf p_k=-\mathbf H_k^{-1}\mathbf g_k,
\qquad
\|\mathbf p_k\|<\Delta_k,
\end{equation}
and
\begin{equation}\label{3.20}
\|\mathbf z_{k+1}-\mathbf z_*\|
\le\frac{L_H}{\kappa}
\|\mathbf z_k-\mathbf z_*\|^2,
\end{equation}
 where $L_H$ is as in Lemma \ref{lem3.2}.
\end{theorem}

\proof By Theorem~\ref{th3.2} and Lemma~\ref{lem3.1}, we have $\nabla\Phi(\mathbf{z}_{*})=\mathbf{0}$ and $\mathbf{z}_{*}\in\mathcal{L}_{0}$. Set $m=\kappa/2$, and let $M_{H},L_{H}>0$ be the constants from Lemma~\ref{lem3.2}. Since $\mathbf{H}_{*}\succ 0$ and $\mathbf{H}$ is continuous, choose $0<\hat{r}\le\Delta_{\max}$ sufficiently small such that $\mathbf{H}(\mathbf{z})\succeq m\mathbf{I}_{2n}$ for all $\mathbf{z}\in B(\mathbf{z}_{*},\hat{r})$ and
\begin{equation}\label{3.25}
  \frac{L_{H}\hat{r}}{2}<m,
  \qquad
  \frac{L_{H}M_{H}\hat{r}}{3m^{2}}<1-\eta_{2}.
\end{equation}
Because $\mathbf{z}_{*}\in\mathcal{L}_{0}$ and $\hat{r}\le\Delta_{\max}$, we have $B(\mathbf{z}_{*},\hat{r})\subset\mathcal{K}$, so the bounds in Lemma~\ref{lem3.2} hold on $B(\mathbf{z}_{*},\hat{r})$.

Consider an iterate $\mathbf{z}_{k}\in B(\mathbf{z}_{*},\hat{r})$, and set $\mathbf{e}_{k}=\mathbf{z}_{k}-\mathbf{z}_{*}$. Since $\mathbf{H}_{k}\succeq m\mathbf{I}_{2n}\succ 0$ and Algorithm~\ref{alg1} does not terminate finitely, we have $\mathbf{g}_{k}\ne\mathbf{0}$ and hence $\mathbf{p}_{k}\ne\mathbf{0}$. By \eqref{3.5} and $\mathbf{H}_{k}+\mu_{k}\mathbf{I}_{2n}\succeq m\mathbf{I}_{2n}$, together with $\nabla\Phi(\mathbf{z}_{*})=\mathbf{0}$ and Lemma~\ref{lem3.2}, we obtain
\begin{equation}\label{3.26}
  \|\mathbf{p}_{k}\|
  \le\frac{\|\mathbf{g}_{k}\|}{m}
  \le\frac{M_{H}}{m}\|\mathbf{e}_{k}\|.
\end{equation}
By the fundamental theorem of calculus and the Lipschitz continuity of $\mathbf{H}$ on $\mathcal{K}$,
\begin{equation}\label{3.27}
  \|\mathbf{H}_{k}\mathbf{e}_{k}-\mathbf{g}_{k}\|
  =\left\|\int_{0}^{1}\big[\mathbf{H}_{k}-\mathbf{H}(\mathbf{z}_{*}+t\mathbf{e}_{k})\big]\mathbf{e}_{k}\,dt\right\|
  \le\frac{L_{H}}{2}\|\mathbf{e}_{k}\|^{2}.
\end{equation}
From \eqref{3.5}, we have $\mathbf{e}_{k}+\mathbf{p}_{k}=(\mathbf{H}_{k}+\mu_{k}\mathbf{I}_{2n})^{-1}(\mu_{k}\mathbf{e}_{k}+\mathbf{H}_{k}\mathbf{e}_{k}-\mathbf{g}_{k})$. Combining this with \eqref{3.25} and \eqref{3.27} gives
\[
  \|\mathbf{e}_{k}+\mathbf{p}_{k}\|
  \le\frac{\mu_{k}+(L_{H}/2)\|\mathbf{e}_{k}\|}{m+\mu_{k}}\|\mathbf{e}_{k}\|
  \le\|\mathbf{e}_{k}\|,
\]
so $\mathbf{z}_{k}+\mathbf{p}_{k}\in B(\mathbf{z}_{*},\hat{r})$. Furthermore, \eqref{3.5} yields
\[
  -q_{k}(\mathbf{p}_{k})
  =-\mathbf{g}_{k}^{\top}\mathbf{p}_{k}-\frac{1}{2}\mathbf{p}_{k}^{\top}\mathbf{H}_{k}\mathbf{p}_{k}
  =\frac{1}{2}\mathbf{p}_{k}^{\top}\mathbf{H}_{k}\mathbf{p}_{k}+\mu_{k}\|\mathbf{p}_{k}\|^{2}
  \ge\frac{m}{2}\|\mathbf{p}_{k}\|^{2}>0.
\]
Combining this with \eqref{3.6}, \eqref{l3.3}, \eqref{3.25}, and \eqref{3.26} gives
\begin{equation}\label{3.28}
  |1-\rho_{k}|
  \le\frac{L_{H}}{3m}\|\mathbf{p}_{k}\|
  \le\frac{L_{H}M_{H}}{3m^{2}}\|\mathbf{e}_{k}\|
  <1-\eta_{2}.
\end{equation}
Therefore, $\rho_{k}>\eta_{2}>\eta_{0}$, so iteration $k$ is successful.

Since $\mathbf{z}_{*}$ is an accumulation point of $\{\mathbf{z}_{k}\}$, there exists an index $k_{0}$ such that $\mathbf{z}_{k_{0}}\in B(\mathbf{z}_{*},\hat{r})$. By induction, for all $k\ge k_{0}$, iteration $k$ is successful, $\mathbf{z}_{k}\in B(\mathbf{z}_{*},\hat{r})$, and $\|\mathbf{z}_{k+1}-\mathbf{z}_{*}\|\le\|\mathbf{z}_{k}-\mathbf{z}_{*}\|$. Since a subsequence $\{\mathbf{z}_{k_{j}}\}$ converges to $\mathbf{z}_{*}$ and $\{\|\mathbf{z}_{k}-\mathbf{z}_{*}\|\}_{k\ge k_{0}}$ is nonincreasing, we have $\|\mathbf{z}_{k}-\mathbf{z}_{*}\|\to 0$, i.e., $\mathbf{z}_{k}\to\mathbf{z}_{*}$. It then follows from \eqref{3.28} that $\rho_{k}\to 1$.

Because $\rho_{k}>\eta_{2}>\eta_{1}$ for all $k\ge k_{0}$, the radius update rule \eqref{3.8} ensures $\Delta_{k}\ge\Delta_{k_{0}}>0$ for all $k\ge k_{0}$. Meanwhile, since $\mathbf{H}_{k}\succeq m\mathbf{I}_{2n}\succ 0$ for $k\ge k_{0}$, the Newton step $\mathbf{p}_{k}^{N}=-\mathbf{H}_{k}^{-1}\mathbf{g}_{k}$ is well defined and satisfies
\[
  \|\mathbf{p}_{k}^{N}\|\le\frac{\|\mathbf{g}_{k}\|}{m}\to 0
\]
so $\|\mathbf{p}_{k}^{N}\|<\Delta_{k}$ for all sufficiently large $k$. Since $\mathbf{H}_{k}\succ 0$, $\mathbf{p}_{k}^{N}$ is the unique global minimizer of \eqref{3.4}, proving \eqref{3.19}.

Finally, for all sufficiently large $k$, we have $\mathbf{e}_{k+1}=\mathbf{e}_{k}-\mathbf{H}_{k}^{-1}\mathbf{g}_{k}=\mathbf{H}_{k}^{-1}(\mathbf{H}_{k}\mathbf{e}_{k}-\mathbf{g}_{k})$. Applying \eqref{3.27} and $\|\mathbf{H}_{k}^{-1}\|\le 1/m=2/\kappa$ yields \eqref{3.20}.\qed

%The preceding estimates show, by induction, that all subsequent iterations are successful, the iterates remain in this ball, and
%\[
%\|\mathbf z_{k+1}-\mathbf z_*\|
%\le
%\|\mathbf z_k-\mathbf z_*\|,
%\qquad k\ge k_0.
%\]
%Since \(\mathbf z_*\) is an accumulation point, there exists a subsequence \(\{\mathbf z_{k_j}\}\) converging to \(\mathbf z_*\). Moreover, the sequence \(\{\|\mathbf z_k-\mathbf z_*\|\}\) is
%nonincreasing for \(k\geq k_0\). Hence,
%\[
%\|\mathbf z_k-\mathbf z_*\|\to0,
%\]
%which implies \(\mathbf z_k\to\mathbf z_*\). It then follows from \eqref{3.25} that $\rho_k\to1$.

\begin{corollary}\label{co3.2}
Under the assumptions of Theorem \ref{th3.3}, let
$(\lambda_\infty,\mathbf x_*,\mathbf y_*)$ be the positive C-eigentriple associated with
$\mathbf z_*$, where \(\lambda_\infty\) is defined in Corollary \ref{co3.1}. Then
\begin{equation}\label{3.29}
\Phi(\mathbf z_{k+1})-\Phi(\mathbf z_*)
=
O\left(
[\Phi(\mathbf z_k)-\Phi(\mathbf z_*)]^2
\right),
\end{equation}
and
\begin{equation}\label{3.30}
|\lambda_{k+1}-\lambda_\infty|
+\|\mathbf x_{k+1}-\mathbf x_*\|+\|\mathbf y_{k+1}-\mathbf y_*\|
=O(\|\mathbf z_k-\mathbf z_*\|^2).
\end{equation}
\end{corollary}

\proof
Since $\mathbf H_*\succ0$ and $\nabla\Phi(\mathbf z_*)=\mathbf0$, Taylor's theorem yields constants $c_1,c_2>0$ such that
\[
c_1\|\mathbf z_{k+1}-\mathbf z_*\|^2
\le
\Phi(\mathbf z_{k+1})-\Phi(\mathbf z_*)
\le
c_2\|\mathbf z_{k+1}-\mathbf z_*\|^2
\]
for some $c_1,c_2>0$ and all sufficiently large $k$. Combining this with \eqref{3.20},
\[
0\le\Phi(\mathbf z_{k+1})-\Phi(\mathbf z_*)
\le\frac{c_2L_H^2}{\kappa^2}\|\mathbf z_{k+1}-\mathbf z_*\|^4
\le\frac{c_2L_H^2}{c_1^2\kappa^2}
[\Phi(\mathbf z_{k+1})-\Phi(\mathbf z_*)]^2
\]
for all sufficiently large $k$, proving \eqref{3.29}.

Moreover, since \(\mathbf u_*\ne\mathbf0\) and \(\mathbf v_*\ne\mathbf0\), the mapping $(\u,\v)\mapsto\big(\frac{\mathcal{A}\u\v\v}{\|\u\|\|\v\|^{2}},\frac{\u}{\|\u\|},\frac{\v}{\|\v\|}\big)$ is continuously differentiable, and hence locally Lipschitz continuous, near $\z_{*}$. Thus there exists $C>0$ such that, for all sufficiently large $k$,
\[
|\lambda_{k+1}-\lambda_{\infty}|+\|\x_{k+1}-\x_{*}\|+\|\y_{k+1}-\y_{*}\|
\le C\|\z_{k+1}-\z_{*}\|
\le\frac{CL_{H}}{\kappa}\|\z_{k}-\z_{*}\|^{2},
\]
where the last inequality follows from \eqref{3.20}. This establishes \eqref{3.30}.\qed

\section{Numerical experiments}
In this section, numerical experiments are conducted to evaluate the accuracy, computational efficiency, and convergence behavior of the proposed trust-region Newton method (TRN-C) for the C-eigenvalue problem. We compare TRN-C with the proximal alternating minimization (PAM) method \cite{wc23} and the shifted power method of \cite{zl23}. All methods are tested on the same tensor instances using common randomly generated initial directions.

All experiments are performed in MATLAB 9.0 on a computer equipped with AMD Ryzen 7 4800H CPU 2.90GHz and 16 GB random-access memory (RAM). The parameters of TRN-C are set to $(\eta_0,\eta_1,\eta_2)=(10^{-4},0.25,0.75)$, $(\gamma_1,\gamma_2)=(0.25,2)$ and $(\Delta_0,\Delta_{\max})=(1,100)$, and stopping tolerances are chosen as
$\varepsilon_g=\varepsilon_H=10^{-8}$. For the comparisons, we use a common stopping rule for all three methods. Each run stops at the first iterate with $\mathrm{Res}_C\le10^{-8}$ or at the limit of $2000$ iterations, where $\mathrm{Res}_{C}^{(k)}$ is defined in Corollary \ref{co3.1}.

For each physical tensor, $20$ runs are performed from independently generated random initial directions shared across all three methods. Similarly, for each synthetic test configuration, a single random piezoelectric-type tensor is generated and kept fixed, and $20$ runs are performed from shared random initial directions to evaluate the robustness of the algorithms with respect to initialization. For a given tensor and method, $\lambda^{*}$ denotes the largest C-eigenvalue estimate obtained over the $20$ runs, while $\lambda_C^*$ denotes the reference value reported in~\cite{cj23}.
%``Hit'' denotes the number of runs attaining the highest C-eigenvalue found among all compared methods (within a relative error of $10^{-4}$),
The reported CPU time (in seconds), iteration count, and residual $\mathrm{Res}_{C}$ are averaged over the $20$ runs.

\subsection{Piezoelectric tensors from physical applications}
We first consider eight three-dimensional piezoelectric-type tensors arising from physical applications, with their entries taken from \cite{cj23,wc23}. The numerical results are reported in Table~\ref{tab1}.

\begin{example}\label{ex1}
The nonzero entries of $\mathcal A_{\mathrm{VFeSb}}$ are given by
\[
a_{123}=a_{213}=a_{312}=-3.68180667.
\]
\end{example}

\begin{example}\label{ex2}
The nonzero entries of $\mathcal A_{\mathrm{SiO_2}}$ are given by
\[
a_{111}=-a_{122}=-a_{212}=-0.13685,
\qquad
a_{123}=-a_{213}=-0.009715.
\]
\end{example}

\begin{example}\label{ex3}
The nonzero entries of $\mathcal A_{\mathrm{Cr_2AgBiO_8}}$ are given by
\[
\begin{aligned}
a_{123}&=a_{213}=-0.22163,\qquad
a_{113}=-a_{223}=2.608665,~\\
a_{311}&=-a_{322}=0.152485,\qquad
a_{312}=-0.37153.
\end{aligned}
\]
\end{example}

\begin{example}\label{ex4}
The nonzero entries of $\mathcal A_{\mathrm{RbTaO_3}}$ are given by
\[
\begin{aligned}
a_{113}&=a_{223}=-8.40955,\quad
a_{222}=-a_{112}=-a_{211}=-5.412525,\\
a_{311}&=a_{322}=-4.3031,\quad
a_{333}=-5.14766.
\end{aligned}
\]
\end{example}

\begin{example}\label{ex5}
The nonzero entries of $\mathcal{A}_{\mathrm{NaBiS_2}}$ are given by
\[
\begin{aligned}
a_{113}&=-8.90808, \quad
a_{223}=-0.00842,\quad
a_{311}=-7.11526,\\
a_{322}&=-0.6222,\quad
a_{333}=-7.93831.
\end{aligned}
\]
\end{example}

\begin{example}\label{ex6}
The nonzero entries of $\mathcal{A}_{\mathrm{LiBiB_2O_5}}$ are given by
\[
\begin{aligned}
a_{123}&=2.35682,~  a_{112}=0.34929,~
a_{211}=0.16101, ~ a_{222}=0.12562,\\
a_{233}&=0.1361, ~  a_{213}=-0.05587,~
a_{323}=6.91074, ~ a_{312}=2.57812.
\end{aligned}
\]
\end{example}

\begin{example}\label{ex7}
The nonzero entries of $\mathcal{A}_{\mathrm{KBi_2F_7}}$ are given by
\[
\begin{aligned}
a_{111}&=12.64393,~ a_{122}=1.08802,~
a_{133}=4.14350,  ~ a_{123}=1.59052,~
a_{113}=1.96801,\\   a_{112}&=0.22465,
a_{211}=2.59187,~   a_{222}=0.08263,~
a_{233}=0.81041,~   a_{223}=0.51165,\\
a_{213}&=0.71432,~   a_{212}=0.10570,~
a_{311}=1.51254, ~ a_{322}=0.68235,~
a_{333}=-0.23019,\\  a_{323}&=0.19013,~
a_{313}=0.39030, ~ a_{312}=0.08381.
\end{aligned}
\]
\end{example}

\begin{example}\label{ex8}
The nonzero entries of $\mathcal{A}_{\mathrm{BaNiO_3}}$ are given by
\[
a_{113}=a_{223}=0.038385,\qquad
a_{311}=a_{322}=6.89822,\qquad
a_{333}=27.4628.
\]
\end{example}
\begin{table}[ht]
\centering
\caption{Numerical results for eight piezoelectric-type tensors}
\label{tab1}
\small
\renewcommand{\arraystretch}{0.4}
\setlength{\tabcolsep}{9pt}
\begin{tabular}{llccc cc}
\hline
& Method & $\lambda^*$ & Time (s) & Iter & $\mathrm{Res}_{C}^{(k)}$ & $\lambda_C^*$ \\
\hline
{$\mathcal{A}_{\mathrm{VFeSb}}$} & TRN-C & $4.2514$ & $0.0014$ & $7.4$ & $3.12\times 10^{-10}$ & {$ 4.2514 $} \\
& PAM & $4.2514$ & $0.0032$ & $9.6$ & $5.28\times 10^{-9}$ &  \\
& SPM & $4.2514$ & $0.0003$ & $7.3$ & $4.13\times 10^{-10}$ &  \\
{$\mathcal{A}_{\mathrm{SiO_2}}$} & TRN-C & $0.1375$ & $0.0012$ & $12.5$ & $1.06\times 10^{-9}$ & {$ 0.1375 $} \\
& PAM & $0.1375$ & $0.0034$ & $80.0$ & $9.95\times 10^{-9}$ &  \\
& SPM & $0.1375$ & $0.0042$ & $291.9$ & $9.75\times 10^{-9}$ &  \\
{$\mathcal{A}_{\mathrm{Cr_2AgBiO_8}}$} & TRN-C & $2.6258$ & $0.0010$ & $11.0$ & $9.15\times 10^{-10}$ & {$ 2.6258 $} \\
& PAM & $2.6258$ & $0.0043$ & $117.1$ & $6.59\times 10^{-9}$ &  \\
& SPM & $2.6258$ & $0.0104$ & $755.7$ & $9.87\times 10^{-9}$ &  \\
{$\mathcal{A}_{\mathrm{RbTaO_3}}$} & TRN-C & $12.4234$ & $0.0009$ & $7.9$ & $7.72\times 10^{-10}$ & {$12.4234$} \\
& PAM & $12.4234$ & $0.0017$ & $36.8$ & $2.18\times 10^{-9}$ &  \\
& SPM & $12.4234$ & $0.0003$ & $16.1$ & $5.29\times 10^{-9}$ &  \\
{$\mathcal{A}_{\mathrm{NaBiS_2}}$} & TRN-C & $11.6674$ & $0.0009$ & $8.4$ & $8.38\times 10^{-10}$ & {$11.6674$} \\
& PAM & $11.6674$ & $0.0014$ & $54.5$ & $1.26\times 10^{-8}$ &  \\
& SPM & $11.6674$ & $0.0002$ & $9.9$ & $4.66\times 10^{-9}$ &  \\
{$\mathcal{A}_{\mathrm{LiBiB_2O_5}}$} & TRN-C & $7.7376$ & $0.0007$ & $6.6$ & $8.55\times 10^{-10}$ & {$ 7.7376 $} \\
& PAM &$7.7376$  & $0.0015$ & $1113.1$ & $9.35\times 10^{-9}$ &  \\
& SPM &$7.7376$  & $0.0134$ & $999.0$ & $4.43\times 10^{-9}$ &  \\
{$\mathcal{A}_{\mathrm{KBi_2F_7}}$} & TRN-C & $13.5021$ & $0.0009$ & $8.4$ & $3.41\times 10^{-10}$ &{$13.5021$}  \\
& PAM & $13.5021$ & $0.0014$ & $84.7$ & $6.15\times 10^{-9}$ &  \\
& SPM & $13.5021$ & $0.0003$ & $16.7$ & $5.65\times 10^{-9}$ &  \\
{$\mathcal{A}_{\mathrm{BaNiO_3}}$} & TRN-C & $27.4628$ & $0.0010$ & $9.5$ & $3.45\times 10^{-10}$ & {$27.4628$} \\
& PAM & $27.4628$ & $0.0016$ & $54.7$ & $7.29\times 10^{-9}$ &  \\
& SPM & $27.4628$ & $0.0003$ & $14.1$ & $5.95\times 10^{-9}$ &  \\
\hline
\end{tabular}
\end{table}
Table~\ref{tab1} shows that TRN-C obtains C-eigenvalue estimates consistent with the reference values for all eight tensors, with residuals of order $10^{-9}$ or smaller. Moreover, TRN-C achieves the shortest mean CPU time in all cases, demonstrating its accuracy and computational efficiency on the tested problems.
\subsection{Experiments on synthetic tensors}
To further evaluate the numerical performance of TRN-C, we consider two classes of randomly generated piezoelectric-type tensors: general random tensors and sparse random tensors.

\begin{example}\label{ex9}
Let $\mathcal G=(g_{ijk})\in\mathbb R^{n\times n\times n}$, where $g_{ijk}\overset{\mathrm{i.i.d.}}{\sim}\mathcal N(0,1)$. Define $\mathcal A=(a_{ijk})$ by
\[a_{ijk}
=\frac{g_{ijk}+g_{ikj}}{2},
\qquad i,j,k=1,\ldots,n.
\]
\end{example}

We consider five dimensions $n=5,10,20,30,50$. The numerical results are reported in Table~\ref{tab2}.

\begin{table}[ht]
\centering
\caption{Numerical results for Example \ref{ex9}}
\label{tab2}
\small
\renewcommand{\arraystretch}{0.4}
\setlength{\tabcolsep}{10pt}
\begin{tabular}{clcccc}
\hline
$n$ & Method & $\lambda^*$
& Time (s) & Iter & $\mathrm{Res}_{C}^{(k)}$ \\
\hline
{5}
& TRN-C  & 4.7588 & 0.0013 & 8.0 & $1.39\times10^{-9}$ \\
& PAM & 4.7588 & 0.0028 & 82.7 & $8.27\times10^{-9}$ \\
& SPM & 4.7588 & 0.0016 & 58.5 & $8.40\times10^{-9}$ \\
{10}
& TRN-C  & 6.4470 & 0.0019 & 10.5 & $6.57\times10^{-10}$ \\
& PAM & 6.4470 & 0.0045 & 147.2 & $8.75\times10^{-9}$ \\
& SPM & 6.4470 & 0.0051 & 100.0 & $8.89\times10^{-9}$ \\
{20}
& TRN-C  & 9.9451 & 0.0048 & 14.3 & $1.69\times10^{-9}$ \\
& PAM & 9.9451 & 0.0167 & 234.1 & $9.43\times10^{-9}$ \\
& SPM & 9.9451 & 0.0216 & 179.2 & $9.23\times10^{-9}$ \\
{30}
& TRN-C  & 11.9293 & 0.0090 & 15.1 & $1.17\times10^{-9}$ \\
& PAM & 11.8327 & 0.0277 & 275.0 & $9.70\times10^{-9}$ \\
& SPM & 11.8327 & 0.0398 & 179.4 & $9.38\times10^{-9}$ \\
{50}
& TRN-C  & 16.0044 & 0.0189 & 17.2 & $1.58\times10^{-9}$ \\
& PAM & 16.0044 & 0.1114 & 439.9 & $9.51\times10^{-9}$ \\
& SPM & 15.7264 & 0.2237 & 344.4 & $9.73\times10^{-9}$ \\
\hline
\end{tabular}
\end{table}

Table~\ref{tab2} shows that TRN-C achieves smaller C-eigenpair residuals with fewer iterations and shorter CPU times than PAM and SPM across all tested dimensions. These results demonstrate the accuracy and computational efficiency of TRN-C on the tested random tensors.

%The largest C-eigenvalue of $\mathcal A$ is given by
%\[
%\lambda_C^*=\|\mathbf a\|\|\mathbf b\|^2,
%\]
%with corresponding unit C-eigenvectors
%\[
%\mathbf x^*=\frac{\mathbf a}{\|\mathbf a\|},
%\qquad
%\mathbf y^*=\frac{\mathbf b}{\|\mathbf b\|}.
%\]
%For each dimension $n$, five tensor instances are
%generated using MATLAB's \texttt{randn} function
%with the random seed
%\[
%s_{n,t}=1+100003n+1009t,
%\qquad t=1,\ldots,5.
%\]
%The random number generator is initialized by
%\texttt{rng(s,'twister')} with $s=s_{n,t}$.

\begin{example}\label{ex10}
Let $\mathcal G=(g_{ijk})$ be as in Example~\ref{ex9}. For $p\in\{0.5,0.8,0.9\}$, define the sparse
piezoelectric-type tensor $\mathcal A=(a_{ijk})$ by
\[
a_{ijk}=a_{ikj}=
\begin{cases}
0, & \text{with probability }p,\\
\dfrac{g_{ijk}+g_{ikj}}{2},
& \text{with probability }1-p,
\end{cases}
\quad 1\leq i\leq n,\quad 1\leq j\leq k\leq n.
\]
The zero/nonzero choices are made independently for each pair $(j,k)$ and shared across all
first-index positions.
\end{example}

We consider $n\in\{10,20,50\}$ and $p\in\{0.5,0.8,0.9\}$. The numerical results are reported in
Table~\ref{tab3}.

\begin{table}[ht]
\centering
\caption{Numerical results for Example \ref{ex10}}
\label{tab3}
\small
\renewcommand{\arraystretch}{0.29}
\setlength{\tabcolsep}{10pt}
\begin{tabular}{cclcccc}
\hline
$n$ & $p$ & Method & $\lambda^*$ & Time (s) & Iter & $\mathrm{Res}_{C}^{(k)}$ \\
\hline
{10}
& {0.5}
& TRN-C & 5.7637 & 0.0018 & 9.8 & $3.28\times10^{-10}$ \\
& & PAM & 5.7637 & 0.1076 & 97.9 & $8.35\times10^{-9}$ \\
& & SPM & 5.7637 & 0.1069 & 83.6 & $8.21\times10^{-9}$ \\
& {0.8}
& TRN-C & 3.6637 & 0.0016 & 9.8 & $6.24\times10^{-10}$ \\
& & PAM & 3.5776 & 0.1240 & 92.0 & $9.57\times10^{-9}$ \\
& & SPM & 3.6629 & 0.0876 & 80.5 & $2.49\times10^{-9}$ \\
& {0.9}
& TRN-C & 4.5175 & 0.0017 & 10.6 & $6.91\times10^{-11}$ \\
& & PAM & 4.5175 & 0.1051 & 90.4 & $6.29\times10^{-9}$ \\
& & SPM & 4.5175 & 0.0834 & 76.6 & $4.20\times10^{-9}$ \\
\hline
{20}
& {0.5}
& TRN-C & 7.9277 & 0.0035 & 11.0 & $4.68\times10^{-10}$ \\
& & PAM & 7.9277 & 0.1802 & 129.2 & $9.11\times10^{-9}$ \\
& & SPM & 7.9277 & 0.1212 & 175.9 & $9.50\times10^{-9}$ \\
& {0.8}
& TRN-C & 5.7807 & 0.0043 & 12.3 & $9.68\times10^{-10}$ \\
& & PAM & 5.7777 & 0.1302 & 101.6 & $8.91\times10^{-9}$ \\
& & SPM & 5.7806 & 0.1129 & 105.2 & $9.28\times10^{-9}$ \\
& {0.9}
& TRN-C & 6.4039 & 0.0036 & 9.9 & $4.46\times10^{-10}$ \\
& & PAM & 6.4039 & 0.0558 & 91.4 & $4.74\times10^{-9}$ \\
& & SPM & 6.4039 & 0.0435 & 76.0 & $1.39\times10^{-9}$ \\
\hline
{50}
& {0.5}
& TRN-C & 12.1135 & 0.0191 & 17.0 & $1.55\times10^{-9}$ \\
& & PAM & 11.8900 & 0.5881 & 353.3 & $9.73\times10^{-9}$ \\
& & SPM & 12.1135 & 0.3617 & 250.9 & $9.56\times10^{-9}$ \\
& {0.8}
& TRN-C & 9.7254 & 0.0145 & 12.7 & $1.37\times10^{-9}$ \\
& & PAM & 9.7254 & 0.2474 & 144.5 & $9.37\times10^{-9}$ \\
& & SPM & 9.7254 & 0.1986 & 153.2 & $9.43\times10^{-9}$ \\
&{0.9}
& TRN-C & 8.6759 & 0.0141 & 12.4 & $5.21\times10^{-10}$ \\
& & PAM & 8.3724 & 0.1417 & 89.6 & $9.17\times10^{-9}$ \\
& & SPM & 8.3724 & 0.0281 & 55.4 & $8.60\times10^{-9}$ \\
\hline
\end{tabular}
\end{table}
Table~\ref{tab3} shows that TRN-C achieves the smallest mean C-eigenpair residuals, the fewest iterations, and the shortest mean CPU times for all tested configurations. These results demonstrate the favorable accuracy and computational efficiency of TRN-C on the tested sparse random tensors.

\subsection{Numerical verification of convergence properties}
To examine the convergence behavior of TRN-C, we first compare the C-eigenpair residuals of TRN-C, PAM, and SPM on representative piezoelectric-type tensors. We then investigate the convergence properties established in Theorem~\ref{th3.1} and Corollary~\ref{co3.1}.

\begin{figure}[ht]
\centering
\begin{minipage}{0.48\textwidth}
\centering
\includegraphics[width=\linewidth]{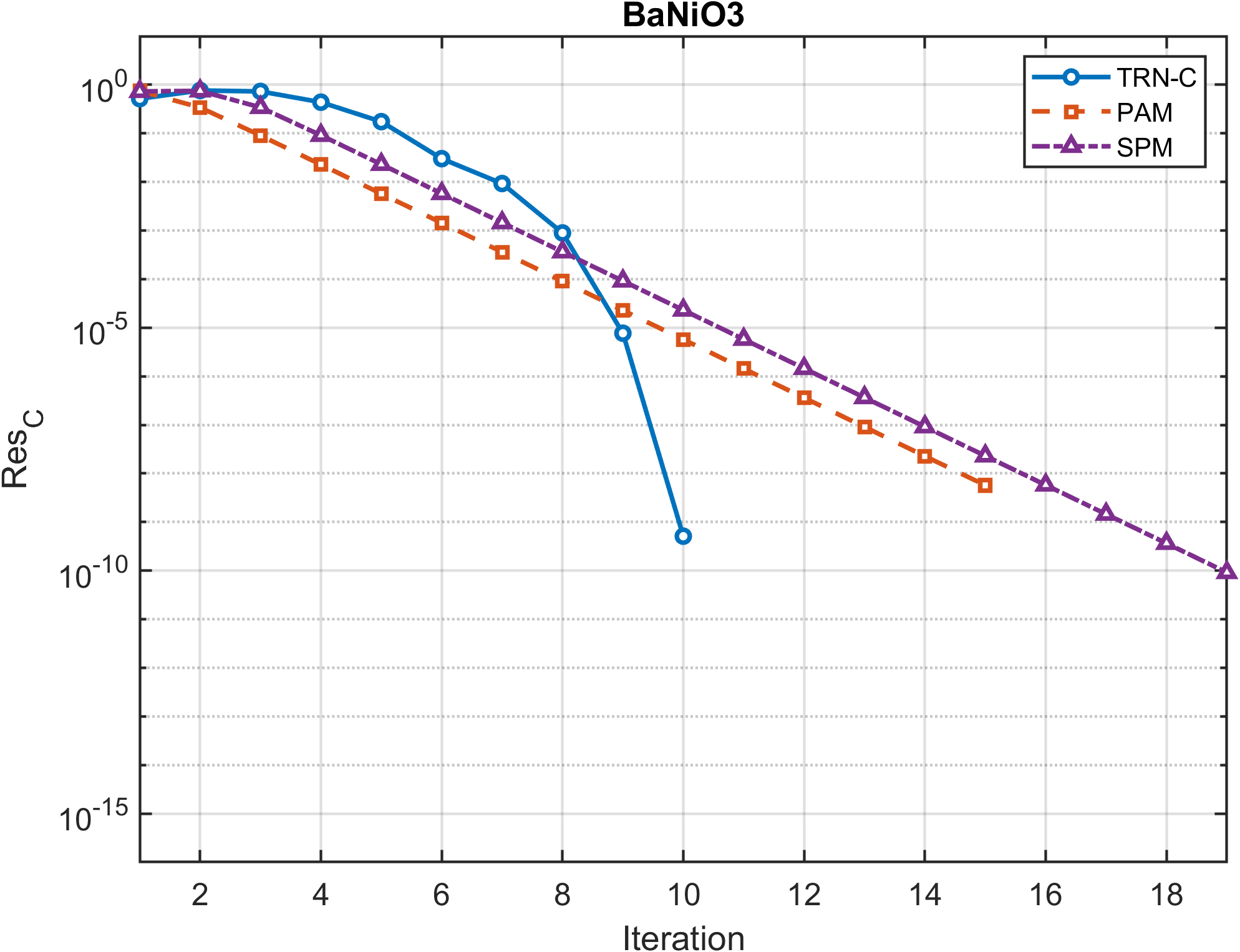}
\par\small (a) BaNiO$_3$
\end{minipage}
\hfill
\begin{minipage}{0.48\textwidth}
\centering
\includegraphics[width=\linewidth]{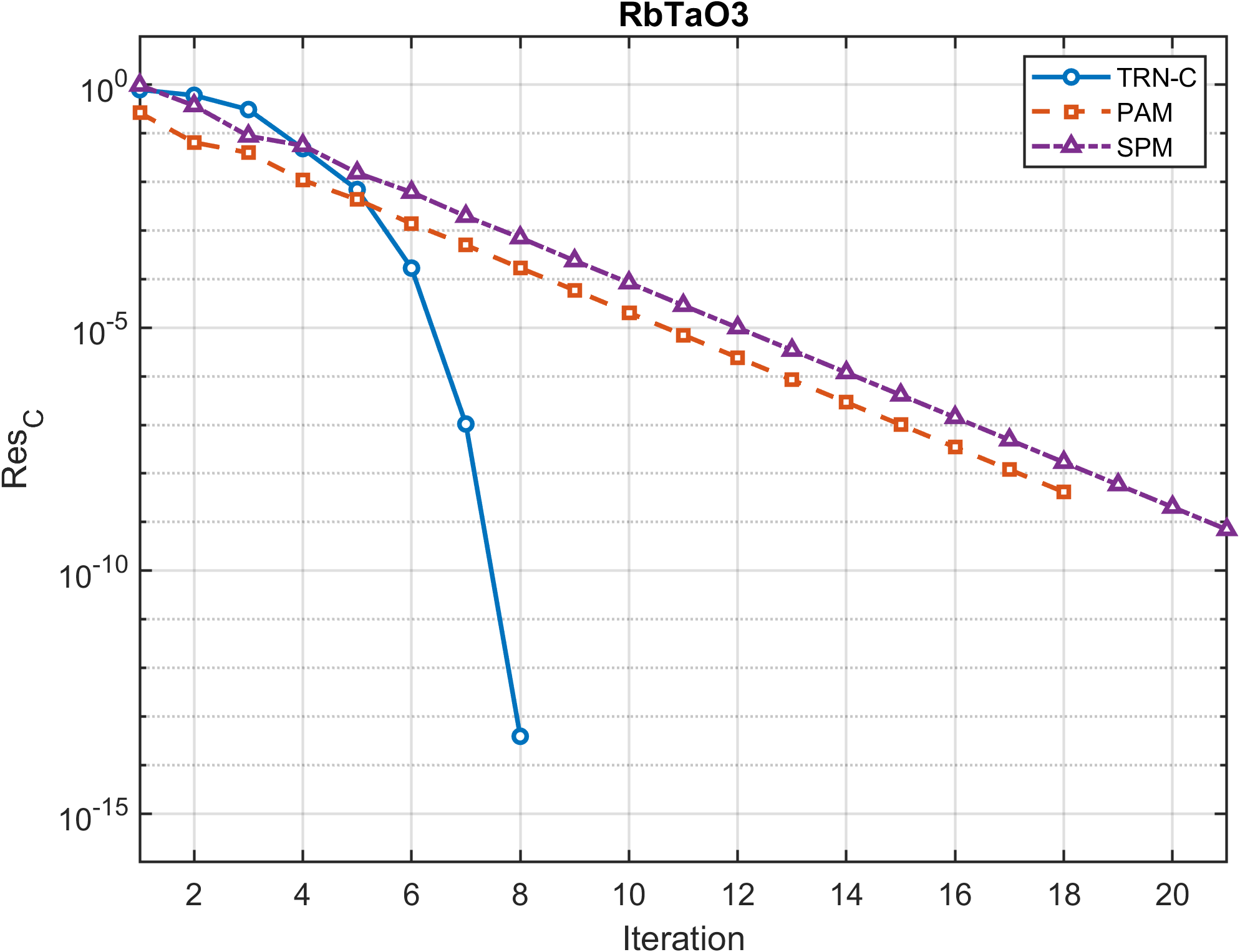}
\par\small (b) RbTaO$_3$
\end{minipage}
\caption{C-eigenpair residual convergence for BaNiO$_3$ and RbTaO$_3$}
\label{f1}
\end{figure}

Figure~\ref{f1} shows the C-eigenpair residuals of the three methods for RbTaO$_3$ and BaNiO$_3$. In both cases, TRN-C exhibits a rapid decrease in the residual during the later iterations and attains small residuals in fewer iterations than PAM and SPM.

To illustrate the convergence results in Theorem~\ref{th3.1} and Corollary~\ref{co3.1}, we consider a randomly generated piezoelectric-type tensor with $n=5$.
\begin{figure}[ht]
\centering
\includegraphics[width=0.45\textwidth]
{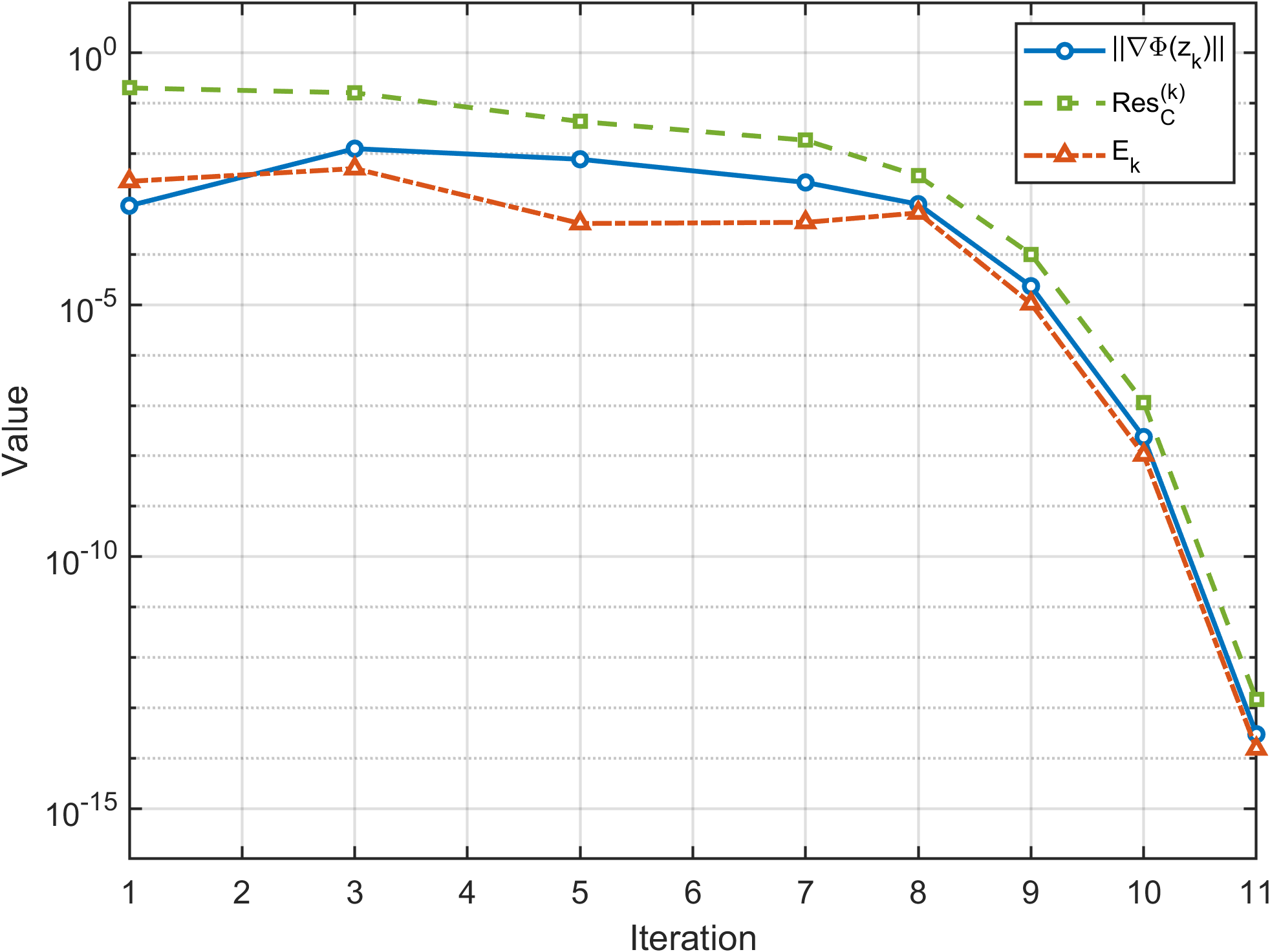}
\caption{Convergence of TRN-C for a random tensor with $n=5$}
\label{f2}
\end{figure}

Figure~\ref{f2} shows the gradient norm $\|\nabla\Phi(\mathbf z_k)\|$, the C-eigenpair residual $\mathrm{Res}_C$, and the norm-balance error $E_k=\left|\|\mathbf v_k\|^2-2\|\mathbf u_k\|^2\right|$.
All three quantities decrease rapidly during the later iterations, consistent with the convergence
results in Section~3.

To examine the local Q-quadratic convergence established in Theorem~\ref{th3.3}, we consider a rank-one piezoelectric-type tensor $\mathcal A=(a_{ijk})\in\mathbb R^{5\times5\times5}$
with $a_{ijk}=a_i b_jb_k$, where
\[
\mathbf a=\frac{(1,2,3,4,5)^\top}{\sqrt{55}},
\qquad
\mathbf b=\frac{(2,-1,1,2,-1)^\top}{\sqrt{11}}.
\]
The corresponding stationary point of $\Phi$ is
\[
\mathbf z_*=
\begin{pmatrix}
\mathbf a/\sqrt{3}\\
\sqrt{2/3}\,\mathbf b
\end{pmatrix},
\]
which satisfies $\nabla\Phi(\mathbf z_*)=\mathbf0$ and $\lambda_{\min}(\nabla^2\Phi(\mathbf z_*))=1>0$.

We initialize TRN-C at $\mathbf z_0=\mathbf z_*+0.34\mathbf w$, where $\mathbf w=(1,-2,1,0,-1,2,0,-1,1,0)^\top/\sqrt{13}$. The iteration errors and the corresponding ratios
are defined by
\[
d_k=\|\mathbf z_k-\mathbf z_*\|,
\qquad
\chi_k=\frac{d_{k+1}}{d_k^2}.
\]
The numerical results are reported in Table~\ref{tab4}.

\begin{table}[htbp]
\centering
\caption{Local Q-quadratic convergence of TRN-C}
\label{tab4}
\renewcommand{\arraystretch}{0.8}
\setlength{\tabcolsep}{25pt}
\begin{tabular}{ccc}
\hline
$k$ & $d_k$ & $\chi_k$\\
\hline
0 & $3.4000\times10^{-1}$  & 0.7935\\
1 & $9.1723\times10^{-2}$  & 1.5405\\
2 & $1.2960\times10^{-2}$  & 1.8969\\
3 & $3.1862\times10^{-4}$  & 1.9780\\
4 & $2.0080\times10^{-7}$  & 1.9862\\
5 & $8.0087\times10^{-14}$ & --\\
\hline
\end{tabular}
\end{table}

Table~\ref{tab4} shows that the errors decrease rapidly and the ratios $\chi_k$ remain bounded in the local convergence phase. These results are consistent with the local Q-quadratic
convergence established in Theorem~\ref{th3.3}.

\section{Conclusions}
In this paper, we studied the computation of the largest C-eigenvalue of piezoelectric-type tensors by reformulating the problem as a smooth, coercive quartic unconstrained optimization problem. We established an exact correspondence between its nonzero stationary points and positive C-eigentriples, showed that its global minimum characterizes the largest C-eigenvalue, and proved that its second-order optimality conditions agree with those of the original constrained problem. Based on this reformulation, we developed a trust-region Newton method using the exact Hessian and analyzed its convergence properties, starting from any initial point with a negative objective value, every accumulation point is a nonzero second-order stationary point yielding a positive C-eigentriple, and local Q-quadratic convergence is achieved when the Hessian is positive definite at an accumulation point. Finally, numerical experiments on practical and randomly generated piezoelectric-type tensors were reported to demonstrate the accuracy and efficiency of the proposed method.

%In this paper, we focused on computing extremal M-eigenvalue of fourth-order partially symmetric tensors by transforming the M-eigenvalue problem into an unconstrained optimization framework.
%Based on a new reformulaton, we proposed a memory gradient method to find an approximate solution of the problem. Furthermore, convergence of the proposed method is established and several numerical examples verify the performance of the algorithm.
\medskip

%\noindent{\bf Acknowledgment} We are very grateful to the editor and the anonymous reviewers for their constructive comments and meaningful
%suggestions on our manuscript.

\end{document}